\documentclass[a4paper, 10pt]{amsart}
\usepackage{amsfonts}\usepackage{amssymb}\usepackage{amsmath}\usepackage{amsthm}
 \allowdisplaybreaks
\usepackage{stackengine}
\usepackage[utf8]{inputenc}
\usepackage{soul}
\usepackage[T1]{fontenc}
\usepackage{empheq}
\usepackage{caption}
\usepackage{latexsym}
\usepackage[final]{graphicx}
\usepackage{layout}
\usepackage{caption}
\usepackage{physics}
\usepackage{subfigure}
\usepackage{mathtools}  
\mathtoolsset{showonlyrefs}  
\usepackage[shortlabels]{enumitem}
\usepackage{verbatim}
\usepackage{pgfplots}
\usetikzlibrary{arrows,shapes}
\pgfplotsset{compat=1.18}
\usepackage{comment}
\usepackage{scalerel}

\usepackage[colorlinks=true,urlcolor=blue,citecolor=red,linkcolor=blue,linktocpage,pdfpagelabels,bookmarksnumbered,bookmarksopen]{hyperref}
\usepackage{tikz}
\usepackage{tikz-3dplot}
\usetikzlibrary{hobby}
\newtheorem{theorem}{Theorem}[section]
\newtheorem{definition}[theorem]{Definition}

\newtheorem{proposition}[theorem]{Proposition}
\newtheorem{lemma}[theorem]{Lemma}
\newtheorem{corollary}[theorem]{Corollary}
\theoremstyle{definition} 
\newtheorem{remark}[theorem]{Remark}

\usepackage{lineno}

\newcommand{\cvd}{\hfill\qedsymbol} 

\def\R{\mathbb{R}}

\def\S{\mathbb{S}}
\def\H{\mathbb{H}}

\def\di12{\mathcal{D}^{1,2}(\R^n)}

\def\l{{\lambda}}

\def\a{{\alpha}}

\def\0l{_{0,\l}}
\def\1l{_{1,\l}}
\def\2l{_{2,\l}}
\def\3l{_{3,\l}}
\def\4l{_{4,\l}}

\def\Om{\Omega}

\def\beq{\begin{equation}}
\def\eeq{\end{equation}}
\newcommand{\dint}{\textnormal{d}}
\newcommand{\dvol}{\ \textnormal{dvol}}
\newcommand{\dsup}{\ \textnormal{d}\sigma}
\newcommand{\mg}{\mathcal{G}}
\newcommand{\bb}{\mathbb{B}}

\newcommand{\hess}{\textnormal{Hess}}
\newcommand{\sa}{\mathcal{S}_{\alpha,-1/2}(u)}
\newcommand{\sap}{\mathcal{S}'_{\alpha,-1/2}(u)}
\newcommand{\sat}{\mathcal{S}_{\alpha,-1/2}(u_t)}
\newcommand{\sapt}{\mathcal{S}'_{\alpha,-1/2}(u_t)}

\newcommand{\andd}{\textnormal{and}}

\def\sideremark#1{\ifvmode\leavevmode\fi\vadjust{\vbox to0pt{\vss
 \hbox to 0pt{\hskip\hsize\hskip1em
 \vbox{\hsize2.1cm\tiny\raggedright\pretolerance10000
  \noindent #1\hfill}\hss}\vbox to15pt{\vfil}\vss}}}%

\newcommand{\Da}{\color{red}}

\newtheorem*{theorem*}{Theorem}

\begin{document}
\title[]{Concavity properties of the torsion function in horoconvex domains of $\mathbb{H}^2$}
\author[Bisterzo]{ Andrea Bisterzo }
\address{Andrea Bisterzo, Centro di Ricerca Matematica Ennio De Giorgi, Scuola Normale Superiore di Pisa, P.za dei Cavalieri, 3  - 56126 Pisa, Italia. E-mail: {\sf andrea.bisterzo@sns.it }}
\author[Raom]{ Daniel Raom }
\address{Daniel Raom Santiago Bezerra Costa Da Silva,  Dipartimento di Scienze di Base e Applicate per l’Ingegneria, Universit\`a degli Studi di Roma \emph{La Sapienza''}, P.le A. Moro 5 - 00185 Roma, Italia. E-mail: {\sf danielraom.santiagobezerra@uniroma1.it}}
\maketitle

\begin{abstract}
The \emph{torsion function}, which solves a Poisson equation with homogeneous Dirichlet boundary conditions, encodes relevant geometric information about the underlying domain. Our aim is to understand how the geometry of the horoconvex domains of $\mathbb{H}^2$ influences its concavity properties.

We adopt two different approaches. The first is based on the constant rank method, which provides a powerful tool for establishing concavity properties through the analysis of the eigenvalues of the Hessian. The second relies on a conformal approach, exploiting suitable transformations that relate the \emph{torsion problem} on a horoconvex domain of the hyperbolic space to the Liouville problem on a convex domain of the plane. These methods provide complementary perspectives on the interplay between the geometry of the domain and the analytic properties of the \emph{torsion function}. As a consequence, we prove that the \emph{torsion function} in a bounded, smooth, horoconvex domains of $\H^2$ always possesses strictly geodesically convex superlevel sets.

Lastly, we present a class of counterexample domains in which the above concavity properties fail, highlighting the sharpness of our results.
\end{abstract}

\tableofcontents

\section{Introduction and statement of the main results}
Let $\H^2$ be the two-dimensional hyperbolic space endowed with its standard metric $g$ of constant curvature $-1.$ Let $\Om \subset \H^2$ be a bounded \emph{horoconvex} domain with smooth boundary (see Section \ref{section_preliminaries}). In the present paper we are interested in studying concavity properties for the solution $u  \in C^2(\Om) \cap C(\overline \Om)$ to the following Dirichlet problem:

    \begin{align} \tag{$T$} \label{BVP0}
        \begin{cases}
            -\Delta^{g} u = 1 &\text{in} \; \; \Om \subset \H^2 \\
             \qquad   u> 0 \quad &\text{in} \; \;  \Om \\
             \qquad   u = 0 \quad &\text{on} \; \; \partial\Om.
          \end{cases}
    \end{align}

\subsection{The planar case $\Om \subset \R^2$}
In the mathematical literature the boundary value problem \eqref{BVP0} is commonly known as the \emph{torsion problem} and the solution $u$ is known as the \emph{torsion function}, terminologies which we here employ, and which originate from the classical Saint-Venant problem of an elastic homogenous cylindrical bar subjected to torsion \cite{SAINT-VENANT}. When the bar is prismatic, i.e. has uniform cross-section, and this cross-section $\Om \subset \R^2$ is a domain, the \emph{torsion function} $u$ coincides (up to a normalization depending on physical parameters) with the so-called \emph{Prandtl stress function}, which describe the shear stresses in the bar induced by a uniform torsion applied to its endpoints. If $\Om \subset \R^2$ is a bounded convex domain, a classical result due to Makar-Limanov \cite{MAKAR-LIMANOV} gives that the superlevel sets of the solution $u$ are strictly convex\footnote{This property is also known as \textit{strict quasiconcavity}.} and that $u$ possesses a unique critical point (a nondegenerate maximum).  In this case, as observed by Kawohl in \cite{KAWOHL}, the technique employed in \cite{MAKAR-LIMANOV} also gives that $\sqrt u$ is a strictly concave function in the convex domain $\Om \subset \R^2$. 

\subsection{The spherical case $\Om \subset \S^2$}
In the case of a uniformly geodesically convex domain $\Om \subset \S^2$ with smooth boundary, Grossi, Provenzano and the second author recently proved in \cite{GROSSI-PROVENZANO-RAOM} that the \emph{torsion function} is also such that $\sqrt u$ is a strictly concave function in $\Om,$ which also implies the geodesic convexity of its superlevel sets and the uniqueness of its critical point (again, a nondegenerate maximum). A result due to Grossi--Provenzano, \cite{GROSSI-PROVENZANO}, gives that the \emph{torsion function} in a geodesically convex domain $\Om \subset \S^2$ with diameter less than $\frac{\pi}{2}$ possesses a unique nondegenerate maximum. More recently, Gladiali--Grossi--Provenzano in \cite{GLADIALI-GROSSI-PROVENZANO} were able to conclude the uniqueness of the nondegenerate maximum without a diameter assumption\footnote{Any geodesically convex domain $\Om \subset \S^2$ must have a diameter less than $\pi$.}, and in fact they proved this holds under a more general condition than the geodesic convexity of $\Om \subset \S^2$, namely, the uniform starshapedness and a geometric condition on the geodesic curvature of the boundary. 

\subsection{The hyperbolic case $\Om \subset \H^2$}
In the case of a geodesically convex domain $\Om \subset \H^2,$ as far as the authors are concerned, there are no results establishing the geodesic convexity of the superlevel sets of the \emph{torsion function} $u$. In fact, a construction due to Shih in \cite{SHIH} gives a geodesically convex domain $\Om \subset \H^2$ such that the first Dirichlet eigenfunction of $-\Delta^g$ in $\Om \subset \H^2$ possesses at least two critical points and at least one superlevel set which fails to be geodesically convex. Although we have not found in the literature a corresponding construction for the \emph{torsion function} $u$ in a geodesically convex domain $\Om \subset \H^2$, Shih’s counterexample suggests that in a geodesically convex domain of $\H^2,$ the superlevel sets of the \emph{torsion function} $u$ should likewise fail to be geodesically convex in general. This indicates that geodesic convexity is not the appropriate notion of convexity to be imposed on the domain in the hyperbolic case if one expects that the superlevel sets be geodesically convex, and thus some stronger hypothesis would be needed. 

A more suitable hypothesis is that of horoconvexity (see Definition \ref{def_horoconvex}), under which some interesting results have been obtained for the \emph{torsion function}. The result of Grossi--Provenzano in \cite{GROSSI-PROVENZANO} also gives that the uniqueness and nondegeneracy of the critical point of the \emph{torsion function} $u$ holds for horoconvex domains $\Om \subset \H^2,$ regardless of a diameter assumption. Besides, Gladiali--Grossi--Provenzano in \cite{GLADIALI-GROSSI-PROVENZANO} prove that these same conclusions hold for a class of uniformly star-shaped domains satisfying a condition on the geodesic curvature of the boundary, which includes certain geodesically convex domains that are not horoconvex\footnote{A horoconvex domain $\Om \subset \H^2$ with smooth boundary is automatically geodesically convex.}. The authors in \cite{GLADIALI-GROSSI-PROVENZANO} also show that this condition is sharp, by constructing a class of star-shaped domains $\Om_b \subset \H^2$ that collapse to a geodesic segment and for which the \emph{torsion function} has an arbitrary number of local maxima. The existence of at least two local maxima forces some superlevel set of $u$ to be disconnected, and hence not geodesically convex. Consequently, if the domains $\Om_b \subset \H^2$ constructed in \cite{GLADIALI-GROSSI-PROVENZANO} were shown to be geodesically convex, they would provide the sought counterexample in $\H^2,$ in analogy to the one given in \cite{SHIH} for the first eigenfunction. However, this is not shown in \cite{GLADIALI-GROSSI-PROVENZANO}, and no such counterexample seems to be available in the literature.

Finally, it has more recently been proved by Zhang--Zhou in \cite{ZHANG-ZHOU} that, in a bounded horoconvex domain $\Om \subset \H^n$ with smooth boundary and sufficiently small diameter, the \emph{torsion function} $u$ is such that $\sqrt u$ is strictly concave. As a consequence, for horoconvex domains satisfying this diameter restriction, the superlevel sets of the \emph{torsion function} $u$ are strictly geodesically convex (see also Remark \ref{Rmk_ZZ}). The proof in \cite{ZHANG-ZHOU} employs an adaptation of the so-called constant rank method, first devised by Caffarelli--Friedman in \cite{CAFFARELLI-FRIEDMAN} for the planar Euclidean case and later generalized by Korevaar--Lewis in \cite{KOREVAAR-LEWIS} for the higher-dimensional Euclidean case. At least in the hyperbolic case, a diameter restriction appears to be an obstruction of the constant rank method, rather than an intrinsic limitation from the problem. A similar restriction already arose in the work of Wei--Xiao in \cite{WEI-XIAO} when studying the logconcavity of the first Dirichlet eigenfunction in horoconvex domains of $\H^2$, an assumption which Dai--Ennis--Nguyen--Wei in \cite{DAI-ENNIS-NGUYEN-WEI} were recently able to remove.

\subsection{Statements of the results}
The main goal of the present paper is to establish:

$$
\boxed{
\begin{gathered}
\text{In any bounded, smooth horoconvex domain of }\H^2,\\
\text{the } \textit{torsion function } u \text{ has strictly geodesically convex superlevel sets.}
\end{gathered}
}
$$
\smallskip

Here we will show this holds regardless of any diameter assumption on the domain. We shall also establish that a geodesic convexity assumption on the domain alone is not enough to conclude this, by explicitly constructing a class of geodesically convex domains of $\H^2$ for which at least one superlevel set of $u$ fails to be geodesically convex. 

\medskip

Our first result establishes a generalized concavity property for the \emph{torsion function} $u$ in horoconvex domains under a diameter assumption. To this aim, let us denote, for every $x\in (0,+\infty)$,
\begin{align}
    \mathcal{F}(x):=\frac{\coth\left(\frac{x}{2}\right)}{\tanh\left(\frac{x}{4}\right)\sinh^2\left(\frac{x}{2}\right)} \qquad \text{and}\qquad \mathcal{G}(x):=\frac{3}{8}\frac{1}{\ln\left(\cosh\left(\frac{x}{2}\right)\right)}.
\end{align}

\begin{theorem} \label{MAIN_CR}
Let $\Om \subset \H^2$ be a bounded horoconvex domain with smooth boundary and such that 
\begin{equation}\label{Eq_condition alpha}
    \alpha^*:=\min\left\{\mathcal{F}(\textnormal{diam}(\Omega)), \mathcal{G}(\textnormal{diam}(\Omega))\right\}\geq 1.
\end{equation}
Denote by $u$ the solution of the Dirichlet problem \eqref{BVP0} in $\Omega$.

Then, for every $\alpha \in \left[1,\alpha^*\right]$
\begin{equation}
    \mathcal{S}_{\alpha,-1/2}(u):=\int_0^u s^{-1/2} e^{-2\alpha s} \textnormal{d}s \quad \text{is strictly concave in } \Om.
\end{equation}
In particular, $u$ possesses strictly geodesically convex superlevel sets and a unique, nondegenerate critical point, which is a maximum. 
\end{theorem}

\begin{remark}
    Condition \eqref{Eq_condition alpha} is satisfied whenever 
    \begin{equation}
    \operatorname{diam} (\Om) \leq 2 \operatorname{arcosh} \left(2 \cos \left(\frac{\pi}{7}\right)\right)=:D^* \approx 2.38841.
    \end{equation}
\end{remark}

 \begin{center}
 \begin{tikzpicture}[scale=0.8]
   \pgfmathsetmacro{\Dstar}{2.388409}
   \pgfmathsetmacro{\xint}{1.634666}
   \pgfmathsetmacro{\yint}{4.613772}
   \pgfmathsetmacro{\xFstart}{1.209826}
   \pgfmathsetmacro{\xGstart}{0.896283}

   \begin{axis}[
     width=10cm,
     height=37.5cm,
     yscale=0.22,
     axis lines=left,
     xlabel={$\operatorname{diam}(\Omega)$},
     ylabel={$\alpha$},
     xlabel style={at={(axis description cs:1.02,0)}, anchor=west},
     ylabel style={at={(axis description cs:0.03,4.71)}, rotate=-90},
     xmin=0, xmax=3.0,
     ymin=0, ymax=15.0,
     tick label style={font=\footnotesize, text=black},
     xtick={0, 1, 2, 3},
     ytick={0, 1, 10, 15},
     extra x ticks={\xint, \Dstar},
     extra x tick labels={
       {$1.6347$},
       {$D^*$}
     },
     extra x tick style={
       tick label style={font=\footnotesize, text=black}
     },
     extra y ticks={\yint},
     extra y tick labels={
       {$4.6138$}
     },
     extra y tick style={
       tick label style={font=\footnotesize, text=black}
     },
     legend style={
       at={(1.155, 4.12)},
       anchor=east,
       draw=none,
       fill=none,
       font=\small
     },
     clip=false
   ]

     \draw[black!65, dashed, semithick] (axis cs:0, 1) -- (axis cs:3.0, 1);
     \draw[black!65, dashed, semithick] (axis cs:\Dstar, 0) -- (axis cs:\Dstar, 15.0);

     \draw[black!55, dashed, thin] (axis cs:0, \yint) -- (axis cs:3.0, \yint);
     \draw[black!55, dashed, thin] (axis cs:\xint, 0) -- (axis cs:\xint, 15.0);

     \addplot[
       red,
       thick,
       domain=\xFstart:3.0,
       samples=300
     ] {
       (cosh(x/2)/sinh(x/2)) / ( (sinh(x/4)/cosh(x/4)) * (sinh(x/2)^2) )
     };
     \addlegendentry{$\mathcal{F}(\operatorname{diam}(\Omega))$}

     \addplot[
       blue,
       thick,
       domain=\xGstart:3.0,
       samples=300
     ] {
       3 / (8 * ln(cosh(x/4)))
     };
     \addlegendentry{$\mathcal{G}(\operatorname{diam}(\Omega))$}

     \fill[black] (axis cs:\Dstar, 1) circle (1.8pt);
     \fill[black] (axis cs:\xint, \yint) circle (1.8pt);

   \end{axis}
 \end{tikzpicture}
 \end{center}

Our second result establishes a strict concavity property for a more general class of transformations of the \emph{torsion function} $u$ in bounded, smooth horoconvex domains of $\H^2$, without any diameter assumption.

\begin{theorem} \label{MAIN_CONF}
Let $\Om \subset \H^2$ be a bounded, smooth, horoconvex domain, and let $u$ be the solution of the Dirichlet problem \eqref{BVP0}. Let us denote, for every $\alpha\in \R$ and $\beta>-1$, the function $\mathcal{S}_{\alpha,\beta}:(0,+\infty)\to \R$ defined as
\begin{equation} \label{S_alpha_beta}
\mathcal{S}_{\alpha,\beta}(t) := \int_0^t s^\beta e^{-2\alpha s} \textnormal{d}s.
\end{equation}
Then, there exists an admissible set $\mathfrak{B}_\Omega\subset \R^2$ such that the function $\mathcal{S}_{\alpha,\beta}(u)$ is strictly concave in $\Omega$ provided $(\alpha,\beta)\in \mathfrak{B}_\Omega$. Moreover,
\begin{align}
    \left[\frac{1}{2},+\infty\right)\times \left(-1,-\frac{1}{2}\right] \subseteq \mathfrak{B}_\Omega.
\end{align}
\end{theorem}

\begin{remark}\label{Remark_importance}
    It is of fundamental importance to stress that the motivation behind the study of the class of $\mathcal{S}_{\alpha,\beta}$-concavities relies in the fact that they generalize the notion of power concavity. Indeed, note that for any $\beta > -1$, $\mathcal{S}_{0,\beta}(u)\sim u^{\beta+1}$ and hence the $\mathcal{S}_{0,\beta}$-concavity of $u$ is equivalent to the concavity of $u^{\beta+1}$, which we are able to recover, for instance, under suitable assumptions on the diameter of the domain (see Corollary \ref{corollary_power_concavities}).
\end{remark}

\begin{remark}
    Although Theorem \ref{MAIN_CONF} strictly generalizes Theorem \ref{MAIN_CR}, we believe that presenting them as separate statements is worthwhile. This choice is motivated by our intention to emphasize the differences between the techniques used for proving the two results, highlighting their respective features, strengths, and limitations.
\end{remark}

As a consequence, we positively answer a question proposed in \cite[Open Problem 5]{GROSSI-RAOM}, by establishing the strict quasiconcavity of the \emph{torsion function} in a horoconvex domain of $\H^2$, as well as some other important geometric properties. 

\begin{corollary} \label{corollary_MAIN_CONF}
    Under the hypotheses of Theorem \ref{MAIN_CONF}, the \emph{torsion function} $u$ of $\Om$ has geodesically convex superlevel sets and a unique, nondegenerate critical point, which is a maximum.
\end{corollary}

Moreover, we also obtain the following power concavity result, as claimed in Remark \ref{Remark_importance}.

\begin{corollary} \label{corollary_power_concavities}
    Let $\Om \subset \H^2$ be a bounded horoconvex domain with smooth boundary and let $u$ be the solution of the Dirichlet problem \eqref{BVP0}. Fixed any $p\in \left(0,\frac{1}{2}\right)$, assume that the diameter of $\Omega$ satisfies
    \begin{align}   \label{threshold_diameter} 
        \operatorname{diam} (\Om) \leq 4\operatorname{arcosh}\left(e^{\widehat{M}_p/2}\right),
    \end{align}
    where $\widehat{M}_p=1-p + \frac{1}{2} W_0 \left( 2(p-1) e^{2(p-1)} \right)$ and $W_0$ is the principal branch of the Lambert function $W$.

    Then, $u^p$ is concave in $\Om$.
\end{corollary}

\begin{remark}
    We stress that Corollary \ref{corollary_power_concavities} is not sharp, in the sense that there may exist a certain $p \in (0, \frac{1}{2})$ and a bounded, smooth, horoconvex domain $\Om \subset \H^2$ with
    \begin{align}
        \operatorname{diam} (\Om) > 4\operatorname{arcosh}\left(e^{\widehat{M}_p/2}\right)
    \end{align}
    but such that $u^p$ is concave in $\Omega$. For instance, any geodesic ball supports a strictly concave, and hence strictly $p$-concave, \emph{torsion function}.
\end{remark}

At last, inspired by the aforementioned counterexample of Shih in \cite{SHIH} and the constructions of Gladiali--Grossi--Provenzano in \cite{GLADIALI-GROSSI-PROVENZANO}, as a last result we construct a bounded, smooth, geodesically convex, non-horoconvex domain $\Om \subset \H^2$ for which the \emph{torsion function} $u$ has at least one superlevel set which is not geodesically convex. 

\begin{theorem} \label{MAIN_COUNTER}
    Assume $1 < a < a^* \approx 1.2598$ and 
    \begin{equation}
        \frac{a-1}{3} + \log \left( \frac{3a}{2a+1}\right) < b < -\frac{a+1}{3} + \log  \left( \frac{3a}{2a-1}\right).
    \end{equation}
    Let
    \begin{equation} \label{torsion_counterexample}
    u(X,Y) := \log(1-X^2-Y^2) + a(X^2-Y^2) + b \quad \text{in } \;  (\H^2, g),
\end{equation}
and define 
\begin{equation}
    \Om_{a,b} := \{(X,Y) \in (\H^2, g) \; \big| \; u(X,Y) > 0 \}.
\end{equation}
    Then,

    \begin{enumerate}
        \item $\Om_{a,b}$ is a bounded, smooth, uniformly  convex, non-horoconvex domain; \label{claim_one}
        \item $u \in C^\infty(\overline{\Om_{a,b}})$ is the unique solution of the Dirichlet problem \eqref{BVP0} on $\Om_{a,b}$; \label{claim_two}
        \item $u$ has only three critical points in $\Om_{a,b}$, namely two nondegenerate strict local maxima and one nondegenerate saddle; \label{claim_three_critical_points}
        \item every superlevel set $\Om_{a,b}^{c_1}:=\{ u>c_1\},$ with $c_1 > b,$ is disconnected and not geodesically convex; \label{claim_super_disconnected}
        \item there exists a superlevel set $\Om_{a,b}^{c_2}:= \{ u > c_2\},$ with $c_2 \leq b,$ which is connected and not geodesically convex. \label{claim_super_connected}
    \end{enumerate}
\end{theorem}

Below we provide a few comments on the above results. 

\begin{remark}\label{Rmk_ZZ}
    We have to compare Theorem \ref{MAIN_CONF} with the recent \cite{ZHANG-ZHOU}, where the authors studied the strict concavity of $\sqrt{u}$ under some diameter assumptions on the horoconvex domain $\Omega\subset \H^n$, for general $n\geq 2$. Although the concavity of the function $\mathcal{S}_{\alpha,-1/2}(u)$ considered in Theorem \ref{MAIN_CR} is weaker than the strict concavity of $\sqrt{u}$, our diameter assumption is less restrictive than the one there obtained, which has an upper bound that can typically chosen to be $\frac{1}{2 \sqrt n}$, which for $n=2$ amounts to $\operatorname{diam} (\Om) \leq \frac{1}{2 \sqrt 2} \approx 0.3536.$  Nevertheless, we have to mention that the result in \cite{ZHANG-ZHOU} holds true in every dimension $n \geq 2$, with a dimensional-dependent upper bound on the diameter of the domain. 
\end{remark}

\begin{remark}
    In Theorem \ref{MAIN_CONF}, we require no diameter assumption on the horoconvex domain. In view of Corollary \ref{corollary_power_concavities}, we remark that for $p=\frac{1}{2}$ the interval $0 < M \leq \widehat{M_p}$ is empty (see Figure \ref{figure_M_interval}). The strict concavity of $\sqrt u$ in an arbitrary bounded, smooth, horoconvex domain $\Om \subset \H^2$ (without any diameter restrictions) remains an open question.
\end{remark}

\subsection{Strategy of the proofs and division of the paper}
In the next we comment on the corresponding strategies used to prove Theorems \ref{MAIN_CR}, \ref{MAIN_CONF} and \ref{MAIN_COUNTER}.

\subsubsection{Strategy of the proof of Theorem \ref{MAIN_CR}}
The proof of Theorem \ref{MAIN_CR} relies on the deformation method, first devised by Caffarelli--Friedman in \cite{CAFFARELLI-FRIEDMAN} and Korevaar--Lewis in \cite{KOREVAAR-LEWIS} for the Euclidean case. Since in this paper we deal with a horoconvex domain $\Om \subset (\H^2, g)$, we will apply this method in the form presented by Wei--Xiao in \cite{WEI-XIAO}, which was developed precisely in this setting.

The deformation method begins by considering a geodesic ball $\mathbb{B} \subset (\H^2, g)$ for which one knows that the Hessian of some transformation $v:= \mg (u)$ is negative definite in $\mathbb{B}$. Then, one deforms the arbitrary bounded, smooth, horoconvex domain of interest $\Om$ into $\bb$ by means of a suitable geometric flow, as studied by Gao-Zhou in \cite{GAO-ZHOU}. As this deformation takes place, boundary estimates for the Hessian of $\mg(u)$ and a constant-rank theorem force its negative definiteness to propagate for all time along the flow. We construct these ingredients in detail in Section \ref{section_constant rank}.

\subsubsection{Strategy of the proof of Theorem \ref{MAIN_CONF}} 
The strategy of the proof of Theorem \ref{MAIN_CONF} is to use the concavity result from Theorem \ref{theorem_arcosh} for the Liouville problem \eqref{BVP_Liouville} in order to obtain some concavity results for the \emph{torsion function} $u$ in the bounded, smooth, horoconvex domain $\Om \subset \H^2$. The proof employs a different strategy from the constant rank method, by means of a suitable composition of a global isometry and a conformal map that allows us to translate the \emph{torsion problem} in a horoconvex domain of $\H^2$ into a Liouville problem in a bounded strictly convex domain of the plane. Then, we apply a recent concavity result for the Liouville problem in the plane due to Li and Xu in \cite{LI-XU} (see also the result of Kennington \cite{KENNINGTON}), and establish the concavity properties that are inherited for the original \emph{torsion problem} in $\H^2$ via this composition of maps. The preliminaries that support this construction are given in Section \ref{section_preliminaries} (see also the diagram below), whilst the complete proof is given in Section \ref{section_CONF}.



\begin{tikzpicture}[
    >=stealth,
    space/.style={
        align=center,
        font=\large
    },
    map/.style={
        ->,
        thick,
        shorten <=4mm,
        shorten >=4mm
    },
    function/.style={
        ->,
        thick,
        shorten <=2mm,
        shorten >=2mm
    },
    relation/.style={
        font=\small,
        align=center
    },
    property/.style={
        font=\small,
        align=center
    },
    equation/.style={
        font=\scriptsize,
        align=center
    }
]


\node[space] (A1) at (-6.75,0)
{$(\Omega,g)$};

\node[space] (B1) at (-2.25,0)
{$(\Omega,h)$};

\node[space] (C1) at (2.25,0)
{$(D,g^{\R^2})$};

\draw[map]
(A1) --
node[above] {$\mathrm{id}$}
(B1);

\draw[map]
(B1) --
node[above] {$F$}
(C1);

\node[relation] at (-4.5,-0.5)
{\textit{conformal map}};

\node[relation] at (0,-0.5)
{\textit{global isometry}};

\node[property] at (-6.75,-1.00)
{$g$};

\node[property] at (-2.25,-1.00)
{$h = e^{2u}g$};

\node[property] at (2.25,-1.00)
{$g^{\R^2} = (F^*)^{-1} h$};

\node[property] at (-6.75,-1.65)
{$K^{g}=-1$};

\node[property] at (-2.25,-1.65)
{$K^{h}=0$};

\node[property] at (2.25,-1.65)
{$K^{g^{\R^2}}=0$};

\node[property] at (-6.75,-2.25)
{$\kappa^g \geq1$};

\node[property] at (-2.25,-2.25)
{$\kappa^{h}= e^{-u} \left( \kappa^g - \partial_\eta u \right) > 0$};

\node[property] at (2.25,-2.25)
{$\kappa^{g^{\R^2}} > 0$};

\node[equation] at (-6.75,-3.15)
{$
\begin{cases}
-\Delta^{g} u=1
& \text{in }\Omega,\\
\quad \quad \, u=0
& \text{on }\partial\Omega
\end{cases}
$};

\node[equation] at (-2.15,-3.15)
{$
\begin{cases}
-\Delta^{h}  u=e^{-2u}
& \text{in }\Omega,\\
\qquad \,  u=0
& \text{on }\partial \Omega
\end{cases}
$};

\node[equation] at (2.55,-3.15)
{$
\begin{cases}
-\Delta^{g^{\R^2}} u
=e^{-2 u}
& \text{in } D,\\
\qquad \quad \,  u=0
& \text{on }\partial D
\end{cases}
$};

\end{tikzpicture}

\subsubsection{Strategy of the proof of Theorem \ref{MAIN_COUNTER}}

The idea is to first consider a smooth radial solution of the torsion equation $-\Delta^g u = 1$ in $\H^2$ and to perturb it by a suitable non-radial harmonic function. This new function depends on two real parameters $a$ and $b$ and still satisfies the torsion equation. 

We then proceed by restricting this function to its positivity set, which gives a class of candidate domains $\Om_{a,b}$ for our counterexample. By construction, it is standard to verify that $\Om_{a,b}$ is a bounded, smooth domain, and that the restriction of $u$ to $\Om_{a,b}$ solves the torsion problem \eqref{BVP0} there.

By choosing carefully the parameters $a$ and $b$, we obtain a class of candidate domains which are uniformly convex, but not horoconvex. More precisely, this choice is constrained by the inequalities given in the statement of Theorem \ref{MAIN_COUNTER}.

One then verifies that, for these admissible values of $a$ and $b$, the \emph{torsion function} $u$ of $\Om_{a,b}$ possesses two nondegenerate maxima and a nondegenerate saddle point. Consequently, we establish that whenever $c_1>b$, every superlevel set $\{ u > c_1\}$ is disconnected, hence automatically fails to be geodesically convex.  Moreover, whenever $c_2 \leq b$ is sufficiently close to $b$, although each superlevel set $\{ u \geq c_2\}$ is connected, it fails to be geodesically convex.


\section{Preliminaries and some basic facts} \label{section_preliminaries}
\subsection{Basics on hyperbolic geometry}
Let $\H^2 := (\H^2, g)$ be the hyperbolic plane, that is, the $2$-dimensional, complete, simply connected Riemannian manifold of constant Gaussian curvature $-1$. Unless otherwise stated, in what follows we identify the hyperbolic plane with the Poincaré disk model, that is,
\begin{align}
    \mathbb H^2 :=\{(X,Y)\in\mathbb R^2:X^2+Y^2<1\} \quad \text{with} \quad g = \frac{4}{1-X^2-Y^2}(\dint X^2+\dint Y^2).
\end{align}

We now recall some basics notions in hyperbolic geometry, which will be useful in the present and in the subsequent sections.

\begin{definition} \label{def_hyperbolic geometry}
\begin{enumerate} [(a)]
    \item A \emph{horocycle} is a complete continuous curve in $\H^2$ whose normal geodesics all converge asymptotically in the same direction. A horocycle has constant geodesic curvature $\kappa_g=1.$

    \item  $\Om \subset \H^2$ is said to be a \emph{horoball} if it is the bounded domain enclosed by a horocyle. 

    \item A bounded domain $\Om \subset \H^2$ is said to be \emph{horoconvex} if at every point $p \in \partial \Om$ there exists a \emph{horoball} which is tangent to $\partial \Om$ at $p$ and which contains $\Omega$. Equivalently, $\Omega$ is the intersection of horoballs. \label{def_horoconvex}
\end{enumerate}
\end{definition}

\begin{remark}\label{Remark_horoconvexity}
\begin{enumerate}
    \item Roughly speaking, in the Poincaré disk model, a horocycle is a circle which is internally tangent to the boundary of the Poincaré disk.
    
    \item If $\Om\subset \H^2$ is smooth, the horoconvexity given in Definition \ref{def_horoconvex} is equivalent to $\kappa_g \geq 1,$ where $\kappa_g$ is the geodesic curvature of the boundary $\partial \Om$ with respect to the outward unit normal vector.
\end{enumerate}
\end{remark}

\subsection{Conformal change of metric}

Let $\Omega\subset \H^2$ be a bounded smooth domain and let $h = e^{2u} g$ be a metric conformal to $g,$ where $u \in C^\infty(\overline \Omega).$ Hereafter and throughout the paper, we shall use the superscripts $g$ and $h$ to respectively denote the operators associated to the metrics $g$ and $h$ (e.g. $\nabla^g$ is the Levi-Civita connection with respect to the metric $g$). Similarly, we shall also denote by $K^g=-1$ and $K^h$ the Gaussian curvatures of $(\Om, g)$ and $(\Om, h),$ and by $\kappa^g$ and $\kappa^h$ the geodesic curvatures of $\partial \Om$ with respect to the metrics $g$ and $h.$   In the following proposition we recall how the covariant Hessian of a smooth function transforms under a conformal change of the metric.

\begin{proposition} \label{proposition_hessian}
     Let $\Om \subset (\H^2, g)$ be a smooth domain and let $h = e^{2u} g$, where $u \in C^\infty(\overline \Omega).$ If $v \in C^\infty( \overline \Om),$ and $\hess^g v$ and  $\hess^h v$ respectively denote the covariant Hessians of $v$ with respect to $g$ and $h,$ then
\begin{equation} \label{formula_hessian}
    \hess^g v = \hess^h v + \textnormal{d}u \otimes \textnormal{d}v + \textnormal{d}v \otimes \textnormal{d}u - g(\nabla^g u, \nabla^g v)\, g.
\end{equation}
\end{proposition}
\begin{proof}
    The proof follows by recalling that, for smooth vector fields $X,Y$, the covariant Hessian of $v$ with respect to the metric $g$ is given by
    \begin{equation} \label{hessian}
    \hess^g v(X,Y) = X(Yv) - (\nabla^g_X Y) v,
\end{equation}
    and there holds the formula (see \cite[Proposition 7.29]{LEE_RM})
       \begin{equation} \label{formula_connection}
    \nabla_X^h Y = \nabla_X^g Y + (X u) Y + (Yu)X - g(X,Y) \nabla^g u.
   \end{equation}
   Substituting \eqref{formula_connection} into \eqref{hessian}, we get \eqref{formula_hessian}.
\end{proof}

In the next lemma we recall the following standard results, stating how the Gaussian curvature, the geodesic curvature of $\partial \Omega$ and the Laplace-Beltrami operator of a smooth function transform under a conformal change of metric.

\begin{lemma}\label{Lemma_conformal change of curvatures}
Let $\Om \subset (\H^2, g)$ be a smooth domain and let $h = e^{2u} g$, where $u \in C^\infty(\overline \Omega)$.  Then,
\begin{align}
    K^h &= e^{-2u} (-1 - \Delta^{g} u) \label{hyperbolic_gaussian_curvature} \\
    \kappa^h &= e^{-u} (\kappa^{g} + \partial_\nu u)\label{hyperbolic_boundary_curvature} \\
    \Delta^h &= e^{-2u} \Delta^{g}, \label{hyperbolic_laplacian_conformal}
\end{align}
where $\nu$ is the outward unit normal to $\partial \Omega$ with respect to the metric $g.$
\end{lemma}

For our purposes, we shall take $\Om \subset (\H^2,g)$ to be a horoconvex domain and $u$ to be the \emph{torsion function} of $\Omega,$ i.e. the solution of problem \eqref{BVP0}. As a consequence of the preceding lemma, we may deduce the following:

\begin{corollary} \label{corollary_map1}
Let $\Om \subset (\H^2, g)$ be a bounded, smooth, horoconvex domain, and let $u \in C^\infty(\overline \Om)$ be the solution of the torsion problem \eqref{BVP0}. Then 
\begin{enumerate} [(a)]
    \item the conformal metric $h:=e^{2u} g$ is flat, i.e. $K_h = 0;$ \label{h_flat}
    \item $(\overline{\Om}, h)$ is strictly convex, i.e. $\kappa_h > 0$; \label{bound_kappa_h}
\item the \emph{torsion function} $u$ solves 
\begin{align}
\begin{cases}
-\Delta^h  u=e^{-2u}
& \text{in }\Omega\\
\qquad \,  u=0
& \text{on }\partial \Omega.
\end{cases}
\end{align}  \label{BVP0_h}
\end{enumerate} 
\end{corollary}

\begin{proof}
In order to prove \ref{h_flat}, it suffices to put $\Delta^g u =-1$ in \eqref{hyperbolic_gaussian_curvature}. 

To prove \ref{bound_kappa_h}, consider the equation \eqref{hyperbolic_boundary_curvature} and recall that, by Remark \ref{Remark_horoconvexity}, the horoconvexity and smoothness of $(\Om, g)$ give $\kappa_{g} \geq 1$ on $\partial \Om,$ while $u=0$ on $\partial \Om$ by equation \eqref{BVP0}. This implies
\begin{equation}
    \kappa_h \geq 1 + \partial_\nu u \quad \text{on } \partial \Om.
\end{equation}
We are going to prove that $\partial_\nu u > -1,$ hence concluding that $\kappa_h > 0$ on $\partial \Om.$ To this aim, let us fix $p\in \partial \Omega $ and consider the horoball $B\subset \H^2$ such that $p\in \partial B$ and $\Omega \subset B$ (the existence of $B$ is implied by the definition of horoconvexity). For simplicity, let us consider the half-space model of the hyperbolic space, still denoted by $(\H^2,g),$ that is
    \begin{align}
        \H^2:=\{(x,y)\in \R\times (0,+\infty)\}\quad \text{with} \quad g_{(x,y)}=\frac{\text{d}x^2+\text{d}y^2}{y^2}.
    \end{align}
With respect to this model, the horoball is given by $B=\{y > c\}$ for some positive constant $c$. Let $v$ be the \emph{torsion function} associated to $B$, which has the explicit expression
    \begin{align}
        v(x,y)=\ln\left(\frac{y}{c}\right).
    \end{align}
Moreover $\nabla^g v=y \partial_y $, which implies that
    \begin{align}
        |\nabla^g v|^2_g \equiv 1 \quad \text{on } \partial B,
    \end{align}
and hence $\nabla^g v(p)=-\nu_p$.
Next, consider the function $w:=v-u$ in $\Omega$. It satisfies
    \begin{align}
        \begin{cases}
            -\Delta^g w=0 & \text{in } \Omega\\ \qquad w\geq 0 & \text{on } \partial \Omega\\ \; \; \,  w(p)=0.
        \end{cases}
    \end{align}   
By the strong maximum principle it follows that $w>0$ in $\Omega$ and hence, by the Hopf lemma,
    \begin{align}
        &0>\partial_\nu w(p)=-1-\partial_\nu u(p),
    \end{align}
that provides $\partial_\nu u(p)>-1$.

Finally, \ref{BVP0_h} follows directly from \eqref{hyperbolic_laplacian_conformal} and \eqref{BVP0}.
\end{proof}

\subsection{Isometry into the Euclidean space}

We proceed by steps to prove that $(\Omega,h=e^{2u}g)$ is isometric to a bounded, convex, smooth domain $D\subset \R^2$. The first ingredient is the strict convexity of $\partial \Omega$ with respect to the metric $h$, provided by the point \ref{bound_kappa_h} in Corollary \ref{corollary_map1}.

The second step is the introduction of the developing map and the study of its properties.

\begin{lemma}\label{Lem_local isometry F}
    Let $(\overline{\Omega},h)$ be a Gaussian-flat, 2-dimensional, simply connected Riemannian manifold with (possibly empty) boundary. Then, there exists a smooth map $F:\overline{\Omega}\to \R^2$ which is
    \begin{enumerate}
        \item a local isometry;
        \item orientation preserving.
    \end{enumerate}
\end{lemma}
\begin{proof}
    We start recalling that, in dimension 2, the vanishing of the Gaussian curvature is equivalent to the vanishing of the whole curvature tensor $R_h$. By \cite[Theorem 7.3]{LEE_RM}, $(\Omega,h)$ is locally flat, in the sense that it is locally isometric to $\R^2$. We follow a similar approach to that used in \cite[Theorem 7.3]{LEE_RM} to prove the present result.

    Let $\{E_1,E_2\}$ a parallel global orthonormal frame on $(\overline{\Omega},h)$, which can be constructed as follows:
    \begin{itemize}
        \item fix a point $p\in \overline{\Omega}$ and consider an orthonormal basis $\{e_1,e_2\}$ of $T_p\overline{ \Omega}$;
        \item fix any point $q\in \overline{\Omega}$, any smooth curve $\gamma$ joining $p$ and $q$ and for any $i=1,2$ consider the parallel transport $E_i$ of $e_i$ along $\gamma$;
        \item by the flatness of $R_h$, the parallel transport of $E_i$ does not depend on the chosen curve (see \cite[Exercise 7.12]{LEE_RM}).
    \end{itemize}
    Now let $\{\omega^1,\omega^2\}$ be the dual coframe to $\{E_1,E_2\}$. Notice that, since $E_1$ and $E_2$ are parallel, then also $\omega^1$ and $\omega^2$ are parallel. Indeed, for any $X\in \mathfrak{X}(\overline{\Omega})$,
    \begin{align}
        (\nabla_X^h \omega^i)(E_j)=X(\omega^i(E_j))-\omega^i (\nabla_X^h E_j) =0.
    \end{align}
    Hence, for any $X,Y\in \mathfrak{X}(\overline{\Omega})$ and denoting by $\mathcal{T}$ the torsion associated to $\nabla^h$ (which is null),
    \begin{align}
        \dint \omega^i(X,Y)=(\nabla^h_X \omega^i)(Y)-(\nabla^h_Y \omega^i)(X)+\omega^i (\mathcal{T}(X,Y))=0.
    \end{align}
    Hence $\omega^i$ and $\omega^j$ are closed forms: since $\overline{\Omega}$ is simply connected, by the Poincaré Lemma there exists $f_1,f_2:\overline{\Omega}\to \R$ smooth such that
    \begin{align}
        \omega^1=\dint f_1 \quad \textnormal{and} \quad \omega^2=\dint f_2.
    \end{align}
    
    We define
    \begin{align}
        F:\overline{\Omega}&\to \R^2\\
        p&\mapsto (f_1(p),f_2(p)).
    \end{align}
    By construction $F$ is smooth and for any $p\in \overline{\Omega}$
    \begin{align}
        \dint_p F (E_j) &= \left(\dint_p f_1 \otimes \partial_1\big|_{F(p)} \right)[E_j(p)] + \left(\dint_p f_2 \otimes \partial_2\big|_{F(p)} \right)[E_j(p)]\\
        &=\omega^1_p(E_j(p)) \partial_1\big|_{F(p)}+\omega^2_p(E_j(p)) \partial_2\big|_{F(p)}\\
        &=\delta^1_j \partial_1\big|_{F(p)} + \delta^2_j \partial_2\big|_{F(p)}.
    \end{align}
    Thus $F$ is an immersion and, in particular, a local isometry.
\end{proof}

Now assume that $(\overline{\Omega},h)$ is compact and strictly convex. Let $\Gamma:=F(\partial \Omega)$ and observe that $\Gamma$ is a closed curve which is immersed in $\R^2$. Moreover, since $F$ is a local isometry, we also have that
\begin{itemize}
    \item $\Gamma$ is convex, i.e. $\kappa_{g^{\R^2}}>0$;
    \item if we denote by $L_h$ and $L_{g^{\R^2}}$ the lengths associated to the Riemannian metrics $h$ and $g^{\R^2}$ respectively, then $L_h(\partial \Omega)=L_{g^{\R^2}}(\Gamma)$.
\end{itemize}
In the following lemma we prove that $\Gamma$ is, in fact, a Jordan curve.

\begin{lemma}\label{Lem_Jordan curve}
    Let $(\overline{\Omega},h)$ be a Gaussian-flat, 2-dimensional, simply connected and compact Riemannian manifold with convex boundary and $F:\overline{\Omega}\to \R^2$ be the orientation preserving local isometry provided in Lemma \ref{Lem_local isometry F}. Then, $\Gamma:=F(\partial \Omega)$ is a Jordan curve.
\end{lemma}
\begin{proof}
    It is clear that $\Gamma$ is a closed and regular curve. It only remains to prove it is simple. By the Gauss-Bonnet theorem
    \begin{align}
        \int_\Omega K_h \dvol^h+ \int_{\partial \Omega} \kappa_h \dsup^h=2\pi \chi(\overline{\Omega})=2\pi,
    \end{align}
    where the last identity follows by the simply connectedness of $\overline{\Omega}$. Since $K_h\equiv 0,$
    \begin{align}
        \int_{\partial \Omega} \kappa_h \dsup^h=2\pi.
    \end{align}
    By the fact that $F$ is a local isometry (and hence preserves the length of $\partial \Omega$ and the boundary curvature $k_h$),
    \begin{align}
        \int_\Gamma \kappa_{g^{\R^2}} \dsup^{g^{\R^2}}=\int_{\partial \Omega} \kappa_h \dsup^h=2\pi.
    \end{align}
    By the Fenchel's theorem (see also \cite{HONDA-TANAKA-YAMAUCHI} and the references therein) $\Gamma$ is simple.
\end{proof}

\begin{remark}
    By positively orienting the curve $\partial \Omega$, since $F$ is orientation preserving, it follows by the previous proof that $\Gamma = F(\partial \Om)$ has oriented total curvature $2\pi,$ and thus its curvature is positively oriented with respect to the bounded connected component of $\R^2\setminus \Gamma.$ 
\end{remark}

To conclude, we use the Lemmas \ref{Lem_local isometry F} and \ref{Lem_Jordan curve} to prove that, in fact, $F$ is a global isometry (i.e. is injective).

\begin{lemma}\label{Lem_global isometry into R2}
     Under the assumptions of Lemma \ref{Lem_Jordan curve}, let $D$ denote the bounded connected component of $\R^2\setminus \Gamma$. Then, $F:(\overline{\Omega},h)\to (\overline{D},g^{\R^2})$ is a global isometry.
\end{lemma}
\begin{proof}
    As already observed, the curvature of $\Gamma$ is positively oriented with respect to $D.$ Fixed any $q\in \R^2\setminus \Gamma$, the winding number of $\Gamma$ in $q$ is (see \cite[Section 2.1]{TAPP})
    \begin{align}\label{Eq_Winding number}
        \textnormal{wind}(\Gamma,q):=\begin{cases}
            1 & \text{if } q\in D\\ 0 & \text{if } q\in \R^2\setminus \overline{D}.
        \end{cases}
    \end{align}
    Moreover, denoting by $\text{deg}(F,\Omega,q)$ the degree of the map $F$ in $q$, we have (see \cite[Propositions 4.5 and 5.6]{OUTERELO-RUIZ} 
    \begin{align}\label{Eq_Degree and winding number}
        \text{wind}(\Gamma,q)=\text{deg}(F,\Omega,q)=\sum_{p\in F^{-1}(q)} \text{sign}(\det(\dint_p F)).
    \end{align}
    Since $F$ is orientation preserving, $\dint F$ has positive determinant and thus we have
    \begin{align}
        \quad \; \; \, q\in D \quad \xRightarrow{\text{\eqref{Eq_Winding number}}} \quad \text{wind}(\Gamma,q)=1 \quad \xRightarrow{\text{\eqref{Eq_Degree and winding number}}} \quad \#F^{-1}(q)=1
    \end{align}
    and
    \begin{align}\label{App0_Eq_global isometry}
        q\in \R^2\setminus \overline{D} \quad \xRightarrow{\text{\eqref{Eq_Winding number}}} \quad \text{wind}(\Gamma,q)=0 \quad \xRightarrow{\text{\eqref{Eq_Degree and winding number}}} \quad \#F^{-1}(q)=0.
    \end{align}
    This implies that $D\subseteq F(\Omega)$ and that $F\big|_{F^{-1}(D)}$ is injective. If we prove that $F(\Omega)\subseteq D$, then $D=F(\Omega)$ and we conclude the proof.
    
    Suppose by contradiction that there exists $p\in \Omega$ such that $F(p)\notin D$. By \eqref{App0_Eq_global isometry}, we have $F(p)\notin \R^2\setminus \overline{D}$ and hence we can only have $F(p)\in \Gamma$. Since $F$ is a local isometry, then $F$ is a local diffeomorphism and thus there exists $U\subset \Omega$ and $V\subset \R^2$ neighbourhoods of $p$ and $F(p)$ respectively such that $F|_U :U\to V$ is a diffeomorphism. Since $F(p)\in \Gamma$, then $V\cap (\R^2\setminus \overline{D})\neq \emptyset$ and thus there exists $q\in F(\Omega)\cap (\R^2\setminus \overline{D})$, a contradiction. The claim follows.
\end{proof}

\subsection{The Liouville problem}

We shall use the following recent result, proved by Li and Xu in \cite{LI-XU}.

\begin{theorem} \label{theorem_arcosh}
    Let $O \subset \R^n,$ $n \geq 2,$ be a bounded, smooth, strictly convex domain. Let $U \in C^2(O) \cap C^0\left(\overline{O}\right)$ be a solution of the planar Liouville problem 
        \begin{align} \tag{$L$} \label{BVP_Liouville}
        \begin{cases}
            \Delta U = e^U &\text{in} \; \; O \subset \R^2 \\
             \; \; \; U < 0 \quad &\text{in} \; \; O \\
            \; \; \;   U = 0 \quad &\text{on} \; \; \partial O.
          \end{cases}
    \end{align}
 Then $U \in C^\infty(\overline{O}),$ and $\textnormal{arcosh} \left( e^{-U/2} \right)$ is strictly concave in $O.$
\end{theorem}

\begin{remark} \label{remark_li_xu}
    It is important to remark that, in \cite{LI-XU}, Li and Xu prove a stronger result, namely that $\operatorname{arcosh}(e^{-U/2})$ has negative definite Hessian in $O.$
\end{remark}

As noted in \cite{LI-XU}, the Theorem \ref{theorem_arcosh} implies the following:

\begin{corollary} \label{corollary_arcosh}
   Under the assumptions of Theorem \ref{theorem_arcosh}, $\sqrt U$ is strictly concave in $O.$
\end{corollary}

\begin{remark}
    In the more general case of a bounded, smooth, convex domain of $\R^n,$ the (non-strict) square-root concavity of the solution $U$ of the Liouville problem \eqref{BVP_Liouville} has already been proved in the work of Kennington in \cite{KENNINGTON} (see also \cite{KENNINGTON_thesis}). Thus Corollary \ref{corollary_arcosh} gives the stronger conclusion of the strict concavity of $\sqrt{U},$ but at the expense of strengthening the convexity assumption on the domain.
\end{remark}


\section{The constant rank method and the proof of Theorem \ref{MAIN_CR}}\label{section_constant rank}
As mentioned in the Introduction, in the present section we make use of the deformation method in the form employed by Wei--Xiao in \cite{WEI-XIAO}. We shall begin by providing some Hessian estimates in geodesic balls.

\subsection{The case of geodesic balls}

Let us denote, for every $\alpha \in \R,$ the function 
\begin{align}
    \mathcal{S}_{\alpha,-1/2}:(0,+\infty)&\to \R\\ t&\mapsto \int_0^t e^{-2\alpha s} s^{-1/2} \dint s.
\end{align}
The first step aims to prove that the \emph{torsion function} $u$ of any geodesic ball $\bb\subset \H^2$ is such that $\mathcal{S}_{\alpha,-1/2}(u)$ is strictly concave for any $\alpha\geq 0$.

\begin{proposition}\label{Prop_ negative definitness on geodesic balls}
    Let $\bb=B_R\subset (\H^2, g)$ be a geodesic ball of radius $R>0$ and let $u$ be the solution of the Dirichlet problem \eqref{BVP0} on $\bb$.
    
    Then,
    \begin{enumerate}
        \item for every $\alpha \geq 0$ the Hessian of $\mathcal{S}_{\alpha,-1/2}(u)$ is negative definite in $\bb$; 
        \item for every $0\leq \alpha \leq \frac{\coth (R)}{\tanh\left(\frac{R}{2}\right)\sinh^2(R)}$ the tensor field
        \begin{align}
            -\hess^g \sa-\frac{\alpha}{\mathcal{S}_{\alpha,-1/2}'(u)} |\nabla \sa|^2 g
        \end{align}
        is positive definite in $\bb$.
    \end{enumerate}
\end{proposition}
\begin{proof}
    Without loss of generality, we may assume that the center of $\bb$ is $0\in \H^2$. The unique solution to \eqref{BVP0} in $\bb$ is radially symmetric, in the sense that it only depends on the hyperbolic distance $r$ from the origin $0$, and is explicitly given by
    \begin{equation} \label{torsion_radial}
            u(r)=2\log\left(\frac{\cosh\left(\frac{R}{2}\right)}{\cosh\left(\frac{r}{2}\right)}\right).
    \end{equation}
    In particular, notice that $\mathcal{S}_{\alpha,-1/2} (u)$ is radial as well.

    Let us now consider warped product coordinates $(r,\theta)$ on $\H^2$ and a local orthonormal frame $\{ E_r, E_\theta \} = \{ \partial_r, \frac{1}{\sinh (r)} \partial_\theta \}.$ In this frame, the Hessian of a radial function $f$ at the point $p=(r,\theta)$ is given by
\begin{align}
    \hess^g f (r,\theta)=\left[\begin{array}{cc}
        E_r\left(E_r(f)\right) & 0 \\
        0 &  E_r(f) \coth (r)
    \end{array}\right].
\end{align}
    A direct computation yields that, for every $\alpha \geq 0$,
\begin{align}
    E_r\big(\sa \big)(r)\coth (r)=\frac{-\tanh\left(\frac{r}{2}\right) \coth (r) }{e^{2\alpha u(r)}\big(u(r)\big)^{1/2} }<0,
\end{align}
    while, for $0\leq \alpha<\frac{\coth (R)}{\tanh\left(\frac{R}{2}\right)\sinh^2(R)},$
\begin{align}
    E_r\big(\sa \big)(r)\coth (r) &+ \frac{\alpha}{\mathcal{S}_{\alpha,-1/2}'(u)} \Big(E_r\big(\sa\big)\Big)^2 \sinh^2 (r)\\
    &=\frac{-\tanh\left(\frac{r}{2}\right) \left[ \coth (r) - \alpha \tanh(\frac r2) \sinh^2 (r)\right] }{e^{2\alpha u(r)}\big(u(r)\big)^{1/2} } < 0.
\end{align}
Moreover, for every $\alpha\geq 0$
\begin{align}
        &E_r\Big(E_r\big(\sa\big)\Big)(r)\\
        & =\frac{1}{2 e^{2\alpha u(r)}\big(u(r)\big)^{1/2} }\left[-\frac{1}{\cosh^2\left(\frac{r}{2}\right)}-\frac{\tanh^2\left(\frac{r}{2}\right)}{u(r)}-4\alpha\tanh^2\left(\frac{r}{2}\right)\right]< 0,
    \end{align}
while, for $0\leq \alpha<\frac{\coth (R)}{\tanh\left(\frac{R}{2}\right)\sinh^2(R)},$
\begin{align}
        &E_r\Big(E_r\big(\sa\big)\Big)(r)+\frac{\alpha}{\sap}\Big(E_r\big(\sa\big)\Big)^2\\
        & =\frac{1}{2 e^{2\alpha u(r)}\big(u(r)\big)^{1/2} }\left[-\frac{1}{\cosh^2\left(\frac{r}{2}\right)}-\frac{\tanh^2\left(\frac{r}{2}\right)}{u(r)}-2\alpha\tanh^2\left(\frac{r}{2}\right)\right]< 0.
    \end{align}
    The claim follows.
\end{proof}

\subsection{The geometric flow}

The next step aims to show the existence of a perturbed family of domains $\{ \Om_t \}_{t \geq 0}$ such that $\Om_0 := \Om$ and $\Om_t \nearrow \mathbb{B}$ as $t \to +\infty$, i.e. which deforms $\Omega$ into a geodesic ball $\mathbb{B}$, and along which, for every $t>0$ and for every $\alpha \geq 0$, the \emph{torsion function} $u_t$ is $\mathcal{S}_{\alpha,-1/2}$-concave in a tubular neighborhood of $\partial \Omega_t$.

To this aim, we start recalling the following

\begin{theorem}[{\cite[Theorem~1.2]{GAO-ZHOU}}]\label{GZ21_Theorem 1.2}
    Let $X_0: \S^1 \to \H^2$ be a smooth, strictly horoconvex, closed curve enclosing the origin. There exists a unique solution $X:\S^1 \times [0,\infty) \to \H^2$ to the flow 
    \begin{align} \label{geometric_flow_X}
        \begin{cases}\partial_t X(\cdot ,t) = \displaystyle \left( \frac{\phi' - g(\phi\partial_r, \nu_t )}{\kappa - 1} - g\big(\phi\partial_r, \nu_t \big) \right) \nu_t\\
        X(\cdot, 0)=X_0,
        \end{cases}
    \end{align}
    where $\nu_t:= \nu(\cdot, t)$ is the outward unit normal to $\gamma_t:=X(\S^1,t)$, $\kappa$ is the geodesic curvature of $\gamma_t$ and $\phi(r)=\sinh(r)$. Moreover, for each $t \in [0,\infty)$, $\gamma_t$ is strictly horoconvex and converges smoothly and exponentially to a geodesic circle $\gamma_\infty = X_\infty(\S^1)$ centered at the origin.
\end{theorem}

Moreover, by \cite[Proposition 3.3]{GAO-ZHOU}, regarding the solution curve of the flow \eqref{geometric_flow_X} as the graph 
\begin{align}
    \gamma_t=\{(\rho(\theta,t),\theta)\ :\ (\theta,t)\in \S^1\times [0,+\infty)\},
\end{align}
where $\rho: \S^1\times [0,+\infty) \to (0, \infty)$ is a smooth function, for every $t>0$ we have
\begin{equation}\label{GZ21_Estimate in Proposition 3.3}
    \min_{\S^1} \rho(\cdot, 0) \leq \rho(\cdot, t) \leq \max_{\S^1} \rho(\cdot,0).
\end{equation}
In particular, this implies that, denoting by $R>0$ the radius of the geodesic circle $\gamma_\infty$ provided in Theorem \ref{GZ21_Theorem 1.2}, there holds
\begin{align}\label{ineq_radius r_infty}
    R= \frac{1}{2} \text{diam}(X_0(\S^1)).
\end{align}
Moreover, by \eqref{GZ21_Estimate in Proposition 3.3}, any upper bound on the diameter of $X_0(\mathbb{S}^1)$ is inherited by $X_t(\mathbb{S}^1)$ for any $t\in [0,+\infty]$.

\begin{remark} \label{GZ21_Remark}
    By \cite[Proposition 3.2]{GAO-ZHOU} we also have the following curvature pinching estimate for the curvature flow considered in Theorem \ref{GZ21_Theorem 1.2}:
    \begin{align}
        \min_{\S^1} \kappa(\cdot,0)\leq \kappa(\cdot,t)\leq \max_{\S^1} \kappa(\cdot,0).
    \end{align}
   Hence, the machinery presented in Theorem \ref{GZ21_Estimate in Proposition 3.3} allows us to say that if $X_0(\S^1)$ is $\alpha$-convex for some $\alpha\geq 1$ (i.e. if $\kappa(\cdot,0)\geq \alpha$), then $\gamma_t$ is $\alpha$-convex for every $t\in (0,+\infty]$.
\end{remark}

\begin{remark}\label{Rmk_Gradiente u}
    Let $\Omega\subset \H^2$ be a horoconvex, bounded, smooth domain, and let $u$ be the \emph{torsion function} of $\Om$. Fix any $p\in \partial \Omega$ and let $\bb\subset \H^2$ be a horoball containing $\Omega$ and tangent to $\partial \Omega$ at $p$. Let $v$ denote the \emph{torsion function} of $\bb$ and define $w:=v-u$ on $\Omega$, which satisfies
    \begin{align}
        \begin{cases}
            -\Delta^g w=0 & \text{in } \Omega\\ 
            w \geq 0 & \text{on } \partial \Omega.
        \end{cases}
    \end{align}
    By the strong maximum principle and Hopf's Lemma, $w>0$ in $\Om$ and $0 < \partial_\nu w,$ where $\nu$ is the outward unit normal to $\partial \Om.$ Thus $ \partial_\nu v < \partial_\nu u $ on $\partial \Omega$. Moreover $\partial_\nu u = \nabla^g u$ on $\partial \Om$. Since
    \begin{align}
        -\partial_\nu v >-\partial_\nu u>0 \quad \text{on } \partial \Omega
    \end{align}
    we deduce $|\partial_\nu v| > |\nabla^g u|$ on $\partial \Omega$. A direct computation shows that $|\partial_\nu v| =1$, see Section 2, hence providing, by continuity,
    \begin{align}
        |\nabla^g u|<1 \quad \text{in a sufficiently small closed neighbourhood of } \partial \Omega.
    \end{align}
\end{remark}

\begin{definition}
    A bounded, smooth domain $\Om \subset (\H
    ^2, g)$ is said to be \emph{$\alpha$-convex} if the geodesic curvature $\kappa_g$ of $\partial \Om$ satisfies $\kappa_g \geq \alpha.$ 
\end{definition}

\begin{remark}
    For any $\alpha \geq 1,$ any $\alpha$-convex domain is, in particular, horoconvex.
\end{remark}

Arguing as in \cite[Lemma 4.1]{WEI-XIAO}, we get

\begin{proposition}\label{prop_around_boundary}
    Let $\Omega\subset \mathbb{H}^2$ be a bounded, smooth, $\alpha$-convex domain, for $\alpha \geq 1$. Then, there exists a one-parameter family $\{\Omega_t\}_{t\geq 0}$, $\Omega_t \subset \mathbb{H}^2$, of smooth $\alpha$-convex domains, $\alpha \geq 1$, such that 
    \begin{enumerate} 
        \item $\partial \Omega_t \to \partial \Omega$ as $t\to 0$ and $\Omega_t\nearrow \Omega_{\infty}:=\mathbb{B}$ smoothly and exponentially as $t\to +\infty$, where $\mathbb{B}$ is a geodesic ball of radius $R=\frac{1}{2}\textnormal{diam}(\Omega)$;
        \item for every $t>0$, the \emph{torsion function} $u_t$ of $\Omega_t$ is such that the tensor
\begin{equation}\label{eq_tensor sa}
    -\hess^g \sat - \frac{\alpha}{\sapt} |\nabla \sat|^2 g
\end{equation}
        is positive definite in a tubular neighbourhood of $\partial \Om_t.$ In particular, $u_t$ is strictly $\mathcal{S}_{\alpha,-1/2}$-concave in a neighbourhood of $\partial \Omega_t$ for every $\alpha\geq 1$.
    \end{enumerate}
\end{proposition}

For the proof, we follow as in \cite[Lemma 3.4]{SETO-WANG-WEI} and \cite[Lemma 4.1]{WEI-XIAO}.

\begin{proof}
    The first part of the claim is a consequence of Theorem \ref{GZ21_Theorem 1.2} and Remark \ref{GZ21_Remark}.
    
    To follow, we prove the negative definiteness of the tensor \eqref{eq_tensor sa}. For this, fix some $t > 0$ and a boundary point $p \in \partial \Om_t$. Observe that, for every $Y\in T_p \partial \Omega_t$,
    \begin{align}\label{Eq_Hessian level set}
        \hess^g \ u_t(Y,Y)=- |\nabla^g u_t| |Y|^2 \kappa_t(p),
    \end{align}
    where $\kappa_t(p)$ denotes the geodesic curvature of $\partial \Omega_t$ at $p$. Let $V_t\subset \Omega$ be a tubular neighbourhood of $\partial \Omega_t$ which consists of the disjoint union of connected regular level sets $\Sigma_c:=\{u_t=c\}$ of $u_t$,
    \begin{align}
    \overline{V_t}:=\bigsqcup_{c\in [0,a]} \Sigma_c,
    \end{align}
    where $a>0$. In particular, $\nabla^g u_t \neq 0$ in $\overline{V_t}$. This is possible by Hopf's Lemma and the Regular Level Set Theorem (see \cite[Corollary 5.14]{LEE_SM}). Moreover, formula \eqref{Eq_Hessian level set} holds also on any $\Sigma_c \subset \overline{V_t}$, where $\kappa_t$ is now the geodesic curvature of $\Sigma_c$. We also stress that, by Remark \ref{Rmk_Gradiente u}, up to restricting $V_t$ we may assume
    \begin{align}
        \max_{\overline{V_t}} |\nabla^g u_t|<1.
    \end{align}

    Let us now observe that, since 
\begin{itemize}
        \item $\kappa_t \geq \alpha \geq 1$ on $\partial \Omega_t$, and thus $\frac{\kappa_t(p)}{\alpha}\geq 1>\max_{\overline{V_t}} |\nabla^g u_t|$ for each $p \in \partial \Omega_t$;
        \item $\kappa_t$ is continuous in $\overline V_t$, here understood as the geodesic curvature of the level sets of $u_t$ in $\overline V_t$;
    \end{itemize}
then there exists a small tubular neighborhood $W_t\subseteq V_t$ of $\partial \Om_t$, $W_t:=\bigsqcup_{c\in [0,a']} \Sigma_c$ where $0<a'<a$, such that 
 \begin{align}
        \frac{\kappa_t(p)}{\alpha}>\max_{\overline{V_t}} |\nabla^g u_t| \quad \text{for each } p \in  \overline{W}_t.
    \end{align}
Hence, we may define
    \begin{align} \label{h_auxiliary}
        h:=\min\left\{1,\min_{p\in \overline{W_t}} \frac{\kappa_t(p)}{\alpha}\right\}>\max_{\overline{V_t}} |\nabla^g u_t|.
    \end{align}
Without loss of generality, we still denote $V_t := W_t.$

    Let $Y\in \mathfrak{X}(V_t)$, and for any $q\in V_t$ consider the decomposition
    \begin{align}
        Y_q=Y^\top_q+Y^\bot_q,
    \end{align}
    where $Y^\top_q$ and $Y^\bot_q$ are the projections of $Y_q$ on $T_q \Sigma_{u_t (q)}$ and $N_q \Sigma_{u_t (q)}$, respectively. Up to shrinking the tubular neighbourhood $V_t$, the maps
    \begin{align}
        Y^\top: q\mapsto Y^\top_q \quad \text{and} \quad Y^\bot:q\mapsto Y^\bot_q
    \end{align}
    define smooth vector fields on $V_t$.
    
    For every $Y\in \mathfrak{X}(V_t)$ we have, at $q\in V_t$,
    \begin{align}
        &\hess^g\ \sat(Y^\top,Y^\top)+\frac{\alpha}{\sapt} |\nabla^g \sat|^2 |Y^\top|^2 \\
        &= \frac{1}{e^{2\alpha u_t} u_t^{1/2}}  \Big( \hess^g\ u_t(Y^\top,Y^\top) - \frac{1+4\alpha u_t}{2u_t} \underbrace{g(\nabla^g u_t, Y^\top)^2}_{=0} + \alpha |\nabla^g u_t|^2 |Y^\top|^2\Big)\\
        &=\frac{1}{e^{2\alpha u_t} u_t^{1/2}}  \Big( \hess^g\ u_t(Y^\top,Y^\top) + \alpha |\nabla^g u_t|^2 |Y^\top|^2\Big).
    \end{align}
    Thus at $q \in V_t$, by inserting equation \eqref{Eq_Hessian level set} into the above formula, we get
    \begin{align}
        \hess^g\ \sat(Y^\top,Y^\top) &+\frac{\alpha}{\sapt} |\nabla^g \sat|^2 |Y^\top|^2\\
        &=\frac{|Y^\top|^2 |\nabla^g u_t|}{e^{2\alpha u_t} u_t^{1/2}} \Big(\alpha |\nabla^g u_t| - \kappa_t\Big)\\
        &\leq\frac{|Y^\top|^2 |\nabla^g u_t|}{e^{2\alpha u_t} u_t^{1/2}} \alpha \Big( |\nabla^g u_t| - h\Big)
    \end{align}
    where $h\in (0,1],$ defined in \eqref{h_auxiliary}, is such that $\kappa_t\geq h\alpha$ in $V_t$. Therefore, since  $h> \max_{\overline{V_t}} |\nabla^g u_t|$, we deduce that  
    \begin{equation}
        \hess^g\ \sat(Y^\top,Y^\top)+\frac{\alpha}{\sapt} |\nabla^g \sat|^2 |Y^\top|^2 < 0 \quad \text{in } V_t.
    \end{equation}
    On the other hand, for every $Y \in \mathfrak{X}(V_t)$ we also have, at $q \in V_t,$
    \begin{align}
         &\hess^g\ \sat(Y^\bot,Y^\bot)+\frac{\alpha}{\sapt} |\nabla^g \sat|^2 |Y^\bot|^2 \\
        &= \frac{1}{e^{2\alpha u_t} u_t^{1/2}}  \Big( \hess^g\ u_t(Y^\bot,Y^\bot) - \frac{1+4\alpha u_t}{2u_t} g(\nabla^g u_t, Y^\bot)^2 + \alpha |\nabla^g u_t|^2 |Y^\bot|^2\Big) \\
        &\xlongrightarrow[]{q\to \partial \Omega_t} -\infty,
    \end{align}
    since $u_t$ is smooth up to $\partial \Omega_t$ and $u_t\big|_{\partial \Omega_t}=0$.

    By the above computations, it follows that
    \begin{align}
        \hess^g\ \sat(Y^\bot,Y^\bot)+\frac{\alpha}{\sapt} |\nabla^g \sat|^2 |Y^\bot|^2<0
    \end{align}
    in a tubular neighbourhood of $\partial \Omega_t$, possibly smaller than $V_t$, and this proves the last part of the claim.
\end{proof}

\subsection{The constant rank theorem}

Before proceeding with the proof of Theorem \ref{MAIN_CR}, our last ingredient is a constant rank theorem as devised by Korevaar--Lewis \cite{KOREVAAR-LEWIS} (see also \cite{WEI-XIAO}, \cite{ZHANG-ZHOU}), which we shall apply to a suitable tensor $\Lambda.$

\begin{theorem}\label{theorem_constantrank}
    Let $\Om \subset \H^2$ be a bounded, smooth domain. Let $\alpha \geq 1$ and assume that the \emph{torsion function} $u \in C^\infty(\overline \Om)$ of $\Omega$ satisfies $
u\leq \frac{3}{4\alpha}$. If
    \begin{align} \label{tensor_Lambda}
    \Lambda:=-\frac{1}{\mathcal{S}_{\alpha,-1/2}'(u)}\hess^g \sa - \alpha |\nabla^g u|^2 g
\end{align}
    is positive semidefinite in $\Om$, then $\Lambda$ is positive definite in $\Om$.   
\end{theorem}

\begin{proof}
We start noticing that the rank of $\Lambda$ is at least 1 at every point of $\Om,$ since 
\begin{align}
    \operatorname{tr} \Lambda &= -\frac{1}{\sap} \operatorname{tr} \left[ \hess^g \sa \right] - \alpha |\nabla^g u|^2 \operatorname{tr}g \\
    &= 1 + \frac{1}{2u} |\nabla^g u|^2 > 0 \quad \text{in } \Om.
\end{align}
If $\Lambda$ has full rank everywhere, then there is nothing to prove: the positive semidefiniteness and the full rank imply the positive definiteness. Hence, let us assume that there exists an internal point $z \in \Omega$ such that
\begin{equation} \label{rank1}
    \operatorname{rank} \Lambda(z) = 1.
\end{equation}
Define the auxiliary function
\begin{equation}
    \phi (x) := \det \Lambda(x), \quad x\in \Om,
\end{equation}
which is smooth in $\Om$ and satisfies $\phi\geq 0$ in $\Om$ (by assumption). Notice that $\phi(z) = 0$ by our contradiction hypothesis, so that $z$ is a local minimum for $\phi$ in some open neighborhood of $z$. Thence $\nabla^g \phi(z) =0,$ $\hess^g \phi$ is positive semidefinite near $z$, and
\begin{equation}
    \Delta^g \phi(z) \geq 0.
\end{equation}
We shall prove that $\Delta^g \phi(z) < 0$ in order to deduce that there cannot exist an internal point $z \in \Om$ satisfying \eqref{rank1}, from which the claim follows.

Fix a geodesic orthonormal frame $\{ e_1, e_2\}$ at $z$ (hence $\nabla_{e_i}e_j(z)=0$) defined in an open neighbourhood $U$ of $z$ and which diagonalizes $\Lambda$ at $z$. Hence
\begin{align}
\Lambda(z)=\left[\begin{array}{cc}\lambda_1 & 0\\ 0 & 0\end{array}\right].
\end{align}
In $U$ we have
\begin{align}
\phi=\Lambda_{11}\Lambda_{22}-\Lambda_{12}^2 
\end{align}
and hence, since $z$ is a local minimum for $\phi$,
\begin{align}
0&=(e_i(\phi))(z)
=\Lambda_{11}(z)e_i(\Lambda_{22})(z).
\end{align}
Since $\Lambda_{11}(z)=\lambda_1>0$, we get
\begin{align} \label{ei_L22}
e_i(\Lambda_{22})(z)=0 {\Da ,}
\end{align}
and hence
\begin{align}
\nabla \Lambda_{22}(z)=\delta^{ij}e_i(\Lambda_{22})(z) e_j=0.
\end{align}
Next, we compute the second derivatives at $z$:
\begin{align}
e_j(e_i(\phi))(z)= 
\Lambda_{11}(z)e_j(e_i(\Lambda_{22}))(z)-2e_j(\Lambda_{12})(z)e_i(\Lambda_{12})(z),
\end{align}
where we have used \eqref{ei_L22}. This yields
\begin{align}
\hess^g \phi(e_j,e_i)(z) = 
\Lambda_{11}(z)e_j(e_i(\Lambda_{22}))(z)-2e_j(\Lambda_{12})(z)e_i(\Lambda_{12})(z),
\end{align}
providing
\begin{equation}
\label{laplacian_phi}
\boxed{
  \Delta^g \phi(z) = 
 \textnormal{tr}(\Lambda)\,\Delta^g \Lambda_{22}(z)
    - 2|\nabla \Lambda_{12}(z)|^2.
}
\end{equation}

In what follows, we compute the terms in \eqref{laplacian_phi}. We begin with $\Delta^g \Lambda_{22}(z).$ We observe that \eqref{tensor_Lambda} may be rewritten as
\begin{equation}
    \Lambda =-\hess^g u+\left(\frac{1}{2u}+2\alpha\right) \dint{u}\otimes \dint{u}-\alpha |\nabla u|^2 g,
\end{equation}
so that
\begin{align}
\Lambda_{22}=-(\hess^g u)_{22}+\left(\frac{1}{2u}+2\alpha\right) (e_2(u))^2 - \alpha |\nabla u|^2,
\end{align}
and thus we have
\begin{align}
\Delta^g \Lambda_{22}&=-\Delta^g (\hess^g u)_{22}+\Delta^g \left[\left(\frac{1}{2u}+2\alpha\right) (e_2(u))^2\right] - \alpha \Delta^g |\nabla u|^2.
\end{align}
Notice that:
\begin{itemize}
\item by the Bochner identity,
\begin{align}
\Delta^g |\nabla u|^2=2|\hess^g u|^2 - 2|\nabla u|^2;
\end{align}
\item by the Ricci identity,
\begin{align}
\Delta^g(\hess^g u)_{22} &=
-2\left(\hess^g u(e_2,e_2)-\hess^g u(e_1,e_1)\right).
\end{align}
\end{itemize}
Hence, recalling that $\Delta(e_2(u))=e_2(\Delta u)+\textnormal{Ric}(\nabla u, e_2)$ (by the Bochner-Weitzenbock formula for $[\Delta, \nabla_i]$), we have,
\begin{align}
\Delta^g \Lambda_{22}=&
= 2+ 4(\hess^g u)_{22} +\left(\frac{1}{2u^2}+\frac{1}{u^3}|\nabla u|^2\right) (e_2(u))^2\\
&+\left(\frac{1}{2u}+2\alpha\right)\Big[2(e_1(e_2(u)))^2+2(e_2(e_2(u)))^2- 2 (e_2(u))^2\Big]\\
&-2\frac{e_2(u)}{u^2}\Big[e_1(u)e_1(e_2(u))+e_2(u)e_2(e_2(u))\Big] -\alpha2|\hess^g u|^2 + \alpha 2|\nabla u|^2
\end{align}
Now recall that, at $z$,
\begin{align}
& -(\hess^g u)_{11}+\left(\frac{1}{2u}+2\alpha\right) (e_1(u))^2 - \alpha |\nabla u|^2=\lambda_1\\
&-(\hess^g u)_{12}+\left(\frac{1}{2u}+2\alpha\right) e_1(u)e_2(u) =0=-(\hess^g u)_{21}+\left(\frac{1}{2u}+2\alpha\right) e_1(u)e_2(u)\\
&-(\hess^g u)_{22}+\left(\frac{1}{2u}+2\alpha\right) (e_2(u))^2 - \alpha |\nabla u|^2=0
\end{align}
and so, at $z$,
\begin{align}
& e_1(e_1(u))=(\hess^g u)_{11}=-\lambda_1+\left(\frac{1}{2u}+2\alpha\right) (e_1(u))^2 - \alpha |\nabla u|^2\\
&e_1(e_2(u))=(\hess^g u)_{12}=(\nabla u)_{21}=\left(\frac{1}{2u}+2\alpha\right) e_1(u)e_2(u)\\
&e_2(e_2(u))=(\hess^g u)_{22}=\left(\frac{1}{2u}+2\alpha\right) (e_2(u))^2 - \alpha |\nabla u|^2
\end{align}
and, by the Equation \eqref{BVP0}, we also get at $z$
\begin{align}
e_1(e_1(u))=(\hess^g u)_{11}=-1-\left(\frac{1}{2u}+2\alpha\right) (e_2(u))^2 + \alpha |\nabla u|^2.
\end{align}
Hence
\begin{align}
\Delta \Lambda_{22}(z)=&
2\left(\frac{1}{2u}+2\alpha\right)u_2^2-2\alpha |\nabla u|^2+\frac{u_2^2}{2u^2}
-\frac{u_2^2}{4u^3}|\nabla u|^2 8\alpha u\\
&+2+\Big(\frac{1}{2u}+2\alpha\Big)2[u_{12}^2+u_{22}^2]-2\alpha[u_{11}^2+2u_{12}^2+u_{22}^2],
\end{align}
where above and hereafter we denote $u_i:= e_i(u)$ and $u_{ij}:=e_i(e_j(u))$, $i,j=1,2$ for simplicity.
Since
\begin{align}
& u_{12}^2+u_{22}^2=\frac{u_2^2}{4u^2}|\nabla u|^2 + \frac{u_2^2\alpha}{u}|\nabla u|^2+\alpha^2 |\nabla u|^4,\\
& u_{12}^2+u_{11}^2=\frac{u_2^2}{4u^2}|\nabla u|^2 + \frac{u_2^2\alpha}{u}|\nabla u|^2+\alpha^2 |\nabla u|^4 + 1 + \frac{u_2^2}{u}+4\alpha u_2^2 - 2\alpha |\nabla u|^2,
\end{align}
we get
\begin{align}
\Big(\frac{1}{2u}+2\alpha\Big)&2[u_{12}^2+u_{22}^2]-2\alpha[u_{11}^2+2u_{12}^2+u_{22}^2]\\
&=\frac{u_2^2}{4u^3} |\nabla u|^2 + \frac{u_2^2\alpha}{u^2}|\nabla u|^2 + \frac{\alpha^2}{u}|\nabla u|^4 -2\alpha - 2\alpha \frac{u_2^2}{u}-8\alpha^2 u_2^2 + 4\alpha^2 |\nabla u|^2,
\end{align}
which provides
\begin{equation}
\label{aux_Delta_Lambda_22}
\boxed{
\begin{aligned}
\Delta \Lambda_{22}(z)
&= 2(1-\alpha) + 2\alpha(2\alpha-1)|\nabla u|^2 + \frac{\alpha^2}{u}|\nabla u|^4 \\
&\quad {}+ \frac{u_2^2}{4u^3}
    \Big[(1-4\alpha u)|\nabla u|^2
         + 2u + 4(1-2\alpha)u^2 + 16\alpha(1-2\alpha)u^3\Big].
\end{aligned}
}
\end{equation}

\smallskip

Next we compute $\nabla \Lambda_{12}$. First, recall that
\begin{align}
\Lambda_{12}=-(\hess^g u)_{12}+\Big(\frac{1}{2u}+2\alpha\Big) u_1 u_2,
\end{align}
and hence
\begin{align}
&e_1(\Lambda_{12})=-e_1[(\hess^g u)_{12}]-\frac{1}{2u^2}u_1^2 u_2+\Big(\frac{1}{2u}+2\alpha\Big)(u_{11} u_2 + u_1 u_{12}), \label{e1_L12}\\
&e_2(\Lambda_{12})=-e_2[(\hess^g u)_{12}]-\frac{1}{2u^2}u_1 u_2^2+\Big(\frac{1}{2u}+2\alpha\Big)(u_{21} u_2 + u_1 u_{22}). \label{e2_L12}
\end{align}
Since the coordinates are normal, by the Ricci identity, at $z$ we have
\begin{align}
e_1[(\hess^g u)_{12}]&=
e_2[(\hess^g u)_{11}]-u_2,\\
e_2[(\hess^g u)_{12}]
&=e_1[(\hess^g u)_{22}]-u_1.
\end{align}
Also, differentiating $\Delta u=-1$ with respect to $e_2$, at $z$ we have
\begin{align}
& e_2[(\hess^g u)_{11}]=-e_2[(\hess^g u)_{22}],
\end{align}
thus obtaining, at $z$,
\begin{align}
& e_1[(\hess^g u)_{12}]=-e_2[(\hess^g u)_{22}]-u_2.
\end{align}
Lastly, since $\Lambda_{22}$ has a local minimum at $z$, we get $e_2(\Lambda_{22})=0$ and $e_1(\Lambda_{22})=0$, and thus
\begin{align}
& e_2[(\hess^g u)_{22}]=-\frac{1}{2u^2} u_2^3 + \Big(\frac{1}{2u}+2\alpha\Big) 2u_2 u_{22} - 2\alpha (u_1 u_{12}+u_2 u_{22}),\\
& e_1[(\hess^g u)_{22}]=-\frac{1}{2u^2} u_2^2 u_1 + \Big(\frac{1}{2u}+2\alpha\Big) 2u_2 u_{12} - 2\alpha (u_1 u_{11}+u_2 u_{12}).
\end{align}
By putting everything together, \eqref{e1_L12} and \eqref{e2_L12} then rewrite as
\begin{align}
e_1(\Lambda_{12})=&
\frac{u_2}{4u^2}\Big[(2\alpha u-1)|\nabla u|^2 +4(1-2\alpha)u^2 -2u\Big], \\
e_2(\Lambda_{12})=&
-\frac{u_1}{2u}\Big[\alpha |\nabla u|^2 + 2u(2\alpha-1)\Big],
\end{align}
so that we obtain
\begin{equation}
\label{aux_nabla_Lambda_12}
\boxed{
\begin{aligned}
|\nabla \Lambda_{12}(z)|^2
&= \frac{u_2^2}{16u^4}
   \Big[(2\alpha u-1)|\nabla u|^2
        + 4(1-2\alpha)u^2 - 2u\Big]^2 \\
&\quad {}+ \frac{u_1^2}{4u^2}
   \Big[\alpha|\nabla u|^2 + 2u(2\alpha-1)\Big]^2.
\end{aligned}
}
\end{equation}

\smallskip

Hence, by substituting \eqref{aux_Delta_Lambda_22} and \eqref{aux_nabla_Lambda_12} back into \eqref{laplacian_phi}, after some computations we obtain, at $z$:
\begin{align}
\Delta \phi(z)=&
-\frac{\alpha-1}{u}\Big[\alpha |\nabla u|^4+\Big(1+(4\alpha-2)u\Big)|\nabla u|^2 +2u\Big]\\
& +\frac{(2\alpha-1) (e_2(u))^2}{2u^2}\Big[(4\alpha u-3)|\nabla u|^2-2u(4\alpha u+3)\Big]
\end{align}
Since $\alpha\geq1$, the first term is nonpositive.  Moreover, since $u \leq \frac {3}{4\alpha}$ by assumption, and noticing that
\begin{align}
\frac{(2\alpha-1)(e_2(u))^2}{2u^2}>0 \quad \andd \quad -2u(4\alpha u+3)<0,
\end{align}
we get that the second term is negative. Hence
\begin{align}
\Delta\phi(z)<0
\end{align}
getting a contradiction. This completes the proof.
\end{proof}

We observe that given $\Omega\Subset \H^2$ and $\alpha\geq 1$, the condition $u\leq\frac{3}{4\alpha}$ is implied, for instance, assuming
\begin{align}\label{Eq_app diam}
\textnormal{diam}(\Omega)\leq 4 \textnormal{arcosh}\Big(e^{3/(8\alpha)}\Big).
\end{align}
Indeed, denoting by $\mathbb{B}:=B_R(z)\Subset \H^2$ the geodesic ball of radius $R=\frac{\textnormal{diam}(\Omega)}{2}$ and by $U(r):=2\ln \left(\frac{\cosh\left(\frac{R}{2}\right)}{\cosh\left(\frac{r}{2}\right)}\right)$ the (radial) \emph{torsion function} associated to $\mathbb{B}$, by a comparison argument we have
\begin{align}
u(z)\leq U(|z|)\leq \max_{\overline{B_R}} U = 2\ln\left(\cosh\left(\frac{R}{2}\right)\right).
\end{align}
Since $R=\frac{\textnormal{diam}(\Omega)}{2}$, by \eqref{Eq_app diam} we get
\begin{align}
u(z)\leq \frac{3}{4\alpha}.
\end{align}
Combining the above observation with Theorem \ref{theorem_constantrank}, Remark \ref{GZ21_Remark} and \eqref{GZ21_Estimate in Proposition 3.3}, we get

\begin{corollary}\label{cor_constantrank}
    Let $\Omega\subset \H^2$ be a bounded, smooth, $\alpha$-convex domain, $\alpha\geq 1$, and such that $\textnormal{diam}(\Omega)\leq 4 \textnormal{arcosh}\Big(e^{3/(8\alpha)}\Big)\footnote{Equivalently, $\alpha\leq \frac{3}{8} \frac{1}{\ln(\cosh(\text{diam}(\Omega)/4))}$.}$. Fixed $t\geq 0$, denote by $u_t$ the \emph{torsion function} associated to $\Omega_t$, where $\{\Om_t \subset \H^2\}_{t \geq 0}$ is the one-parameter family of bounded, smooth, $\alpha$-convex domains from Proposition \ref{prop_around_boundary}, and assume that the tensor field
    \begin{align}
        \Lambda_t:&=-\frac{1}{\mathcal{S}_{\alpha,-1/2}'(u_t)}\hess^g \sat - \alpha |\nabla^g u_t|^2 g
    \end{align}
    is positive semidefinite in $\overline{\Omega_t}$. Then, $\Lambda_t$ is positive definite in $\overline{\Omega_t}$. In particular, $\Lambda_t$ has constant rank equal to $2$ in $\overline{\Omega_t}$.
\end{corollary}

\subsection{Proof of Theorem \ref{MAIN_CR}}
Let us consider the one-parameter family $\{ \Om_t\}_{t \geq 0}$ constructed in Proposition \ref{prop_around_boundary}, where $\Om_0 := \Om \subset \H^2$. Denote by $\Om_\infty := \mathbb{B} \subset \H^2$ the geodesic ball of radius $R=\frac{1}{2}\text{diam}(\Omega)$ such that $\Omega_t\nearrow \Omega_\infty$ as $t\to +\infty$. For each $t \geq 0,$ we also denote by $u_t$ the corresponding \emph{torsion function} of $\Om_t.$

By Theorem 4.2, we have that $\Om_t \to \Om_ \infty$ smoothly and exponentially as $t \to \infty.$ By Proposition 4.1, the corresponding \emph{torsion function} $u_\infty$ of $\Om_\infty$ is such that the tensor $\Lambda_\infty$ is positive definite in $\Om_\infty$ provided $0 \leq \alpha \leq \frac{\coth (R)}{\tanh \left( \frac{R}{2} \right) \sinh^2 (R)}.$   

By standard elliptic theory, there exists a sufficiently large $T>0$ such that

\begin{itemize}
    \item $u_t$ is strictly $\mathcal{S}_{\alpha,-1/2}$-concave for any $\alpha\geq 1$ and for any $t\geq T$;
    \item $\Lambda_t$ is positive definite for any 
    \begin{align}
        0\leq \alpha \leq \frac{\coth \left(\frac{\text{diam}(\Omega)}{2}\right)}{\tanh\left(\frac{\text{diam}(\Omega)}{4}\right)\sinh^2\left(\frac{\text{diam}(\Omega)}{2}\right)}:= \alpha^*_{\Om} \quad \text{and} \quad t\geq T.
    \end{align}
    Notice in particular that
    \begin{align}
        \frac{3}{8} \frac{1}{\ln\left(\cosh\left(\frac{\text{diam}(\Omega)}{4}\right)\right)}\leq \alpha^*_\Om.
    \end{align}
\end{itemize}

We now fix some $1 \leq \alpha \leq \alpha^*_{\Om}$ and let $t= t^* \in (0,T]$ be the largest $t$ such that $\Lambda_{t}$ fails to be positive definite in $\Om_t.$ This means that $\Lambda_{t^*}$ is positive semidefinite in $\Om_{t^*},$ and so there exists some point $x_0 \in \overline{\Om_{t^*}}$ such that $\operatorname{rank} \Lambda_{t^*} = 1.$ This contradicts Corollary \ref{cor_constantrank}, as $\Lambda_{t^*}$ must have constant rank 2 in $\overline{\Om_{t^*}}.$ 

Thence $\Lambda_{t^*}$ is positive definite in $\overline{\Om_{t^*}}.$ We may then deduce that $\Lambda_t$ is positive definite in $\overline{\Om_t}$ for each $t > 0,$ and thus also for $t=0$ (by continuity). Therefore, the positive definiteness of $\Lambda$ yields
\begin{equation}
    \hess^g \sa < -\alpha \sap |\nabla \sa|^2 g < 0,
\end{equation}
i.e., the negative definiteness of $\hess^g \sa$ in $\Om$, which implies that $\sa$ is strictly concave in $\Om$. In turn, we notice that the positive definiteness of $\hess^g \sa$ in $\Om$ also gives the following bound for the Hessian of $u$ in $\Om$:
\begin{align}
    \hess^g \sa&=\mathcal{S}_{\alpha,-1/2}'(u)\left[\hess^g u- \left(\frac{1}{2u}+2\alpha\right) \textnormal{d}u\otimes \textnormal{d}u\right]\\
    &=\frac{1}{u^{1/2} e^{2\alpha u}}\left[\hess^g u- \left(\frac{1}{2u}+2\alpha\right) \textnormal{d}u\otimes \textnormal{d}u\right] \\
    \\
    &\Longrightarrow \quad \boxed{\hess^g u < \left(\frac{1}{2u}+2\alpha\right) \textnormal{d}u\otimes \textnormal{d}u.}
\end{align}
Finally, the uniqueness and nondegeneracy of the maximum point of $u$ and the strict geodesic convexity of its superlevel sets follow by a standard argument (see e.g. \cite[Corollary 1.6]{GROSSI-PROVENZANO-RAOM}), which we present here for self-containment. Set $v := \sa$. Since $\nabla^g \sa = \sap \nabla^g u$ and $\mathcal{S}_{\alpha,-1/2}(t) = e^{-2\alpha t} t^{-1/2}>0$ for $t>0$, the critical points of $u$ and $v$ coincide. Because $u>0$ in $\Om$ and $u\big|_{\partial \Om}=0$, $u$ attains a global maximum $x_0$ in the interior of $\Om$. Let $x_1 \neq x_0$ be another critical point of $u$ in $\Om$, and suppose without loss of generality that the unique minimizing geodesic segment $\gamma$ which joins them does not contain a different critical point other than $x_0$ and $x_1$.  This geodesic is entirely contained in $\Om$ (since the horoconvexity of $\Om$ implies its geodesic convexity). The derivative of $v$ is strictly decreasing along $\gamma$, hence it cannot vanish at both critical points $x_0$ and $x_1$, and so it must be $x_0=x_1$. In turn, at the unique critical point $x_0$, $\hess^g v(x_0)=S_\alpha'(u(x_0))\,\hess^g u(x_0).$ By our previous argument, $\hess^g v(x_0)$ is negative definite, whence so is $\hess^g u(x_0).$ Thus the maximum is nondegenerate. Now, let $0 < c < u(x_0)$. Since $x_0$ is the unique critical point of $u$, $c$ is a regular value. Since $S_\alpha$ is strictly increasing, $\{u\ge c\}$ is precisely the superlevel set $\{v\ge S_\alpha(c)\}$. By the strict concavity of $v$,
the open geodesic segment joining any two distinct points of this set lies in $\{v>S_\alpha(c)\}$. Thus $\{u\ge c\}$ is strictly
geodesically convex. This completes the proof. 
\cvd


\section{The conformal method and the proof of Theorem \ref{MAIN_CONF}} \label{section_CONF}

As mentioned in the Introduction, the core idea of the proof is to move from the torsion problem \eqref{BVP0} defined on $(\Om, g)$ to the problem 
\begin{align} \label{prob_metric R2}
    \begin{cases}
        -\Delta^{g^{\R^2}} \widehat{u}=e^{-2 \widehat{u}} & \text{in } D\\
        \qquad \quad \,  \widehat{u}=0 & \text{on }\partial D
    \end{cases}
\end{align}
by means of a conformal change of metric and using the global isometry $F$ constructed in Lemma \ref{Lem_global isometry into R2}. Afterwards, a change of variables lets us move from the problem \eqref{prob_metric R2} in $D$ to the planar Liouville problem \eqref{BVP_Liouville} in the rescaled domain $\widetilde D = \sqrt 2 D,$ from which Theorem \ref{theorem_arcosh} guarantees the strict concavity of $\operatorname{arcosh}(e^{-U/2}).$ One then goes back to obtain the concavity of the original \emph{torsion function} in $(\Om, g).$ We enter in the details in the following subsections.

\subsection{The planar problem}

Let us consider $\Om \subset (\H^2, g)$ a bounded, smooth, horoconvex domain and denote by $u: \overline \Om \to \R$ the solution of problem \eqref{BVP0}. By standard elliptic regularity theory, $u \in C^\infty(\overline \Om).$ 

Consider the smooth metric $h= e^{2u} g$, conformal to $g$, defined on $\overline{\Om}$. By Corollary \ref{corollary_map1}, the Riemann-flat Riemannian manifold with boundary $(\overline{\Omega},h)$ is strictly convex and the function $u$ solves the problem
\begin{align}\label{prob_metric h}
    \begin{cases}
        -\Delta^h u=e^{-2u} & \text{in } \Omega\\ u=0 & \text{on } \partial \Omega,
    \end{cases}
\end{align}
where $-\Delta^h$ denotes the Laplace-Beltrami operator of $(\overline{\Om},h)$. By Lemma \ref{Lem_global isometry into R2}, there exists a smooth isometry $F:(\overline{\Omega},h)\to (\overline{D},g^{\R^2})$, where $D\subset \R^2$ is a bounded, smooth, strictly convex domain. Hence, by the invariance of problem \eqref{prob_metric h} under isometries, denoting by $\widehat{u}$ the composition $u\circ F^{-1}$, i.e. the push-forward of $u$ through $F$, we have that $\widehat{u}$ satisfies the Euclidean planar problem \eqref{prob_metric R2}.

Now, denote by $\widetilde D$ the dilation of $D$ by a factor $\sqrt{2}$, i.e.
\begin{align}
\widetilde{D}:= \sqrt 2 D = \{ \sqrt 2 x \;  | \; x \in D \}.
\end{align}
Then, the function
    \begin{align}
        U: \widetilde{D}&\to \R\\ x&\mapsto -2 \widehat{u}\left( \frac{x}{\sqrt 2} \right)
    \end{align}
solves the Liouville problem \eqref{BVP_Liouville} in $\widetilde{D}$. By Theorem \ref{theorem_arcosh}, the function $\text{arcosh} \left( e^{-U/2} \right)$ is strictly concave in $\widetilde D.$ In fact, by Remark \ref{remark_li_xu}, there holds the stronger property that $\text{arcosh} \left( e^{-U/2} \right)$ has negative definite Hessian.

\begin{remark} \label{Rmk_negative definiteness}
Since $\operatorname{arcosh}\left( e^{-U(x)/2} \right)= \left(\operatorname{arcosh}(e^{\widehat{u}(x)})\right)\circ T$, where
    \begin{align}
        T:\widetilde{D}&\to D\\ x&\mapsto \frac{x}{\sqrt{2}},
    \end{align}
the negative definiteness of the Hessian of $\operatorname{arcosh} \left( e^{-U/2} \right)$ in $\widetilde D$ is equivalent to that of the Hessian of $\operatorname{arcosh}(e^{\widehat{u}})$ in $D$.
\end{remark}

\subsection{Hessian estimates}

As a direct consequence of the negative definiteness of the Hessian of $\operatorname{arcosh}(e^{\widehat{u}})$ in $D$ (see Remark \ref{Rmk_negative definiteness}), we obtain the following upper bound for the Hessian of $u$ with respect to the original hyperbolic metric $g$.

\begin{lemma}\label{lemma_bound_hessian_g_u}
Let $\Om\subset (\H^2, g)$ be a bounded, smooth horoconvex domain, and let $u \in C^\infty(\overline \Om)$ be the solution of \eqref{BVP0}. Then, the following estimate holds
\begin{equation} \label{bound_hessian_g_u}
    \hess^{g} u < \frac{2 e^{2u}-1}{e^{2u}-1} \textnormal{d}u \otimes \textnormal{d}u -   |\nabla^{g} u|^2_{g} \, g \quad \text{in } \Om.
\end{equation}
\end{lemma}

\begin{proof}
    Recall that the Hessian of $\text{arcosh}(e^{\widehat{u}})$ is negative definite in $(D, g^{\R^2})$. By invoking Lemma \ref{Lem_global isometry into R2}, this implies that the Hessian of the function $\operatorname{arcosh}(e^u)$ is negative definite in $(\Om, h).$ By setting $v:= \operatorname{arcosh}(e^u)$ and using the standard formula for the covariant Hessian of a composition, one has
    \begin{align}
    &\hess^h v = \frac{1}{\sqrt{1-e^{-2u}}} \left( \hess^h u - \frac{1}{e^{2u}-1} \textnormal{d}u \otimes \textnormal{d}u \right) < 0 \\
    \iff &\hess^h u  < \frac{1}{e^{2u}-1} \textnormal{d}u \otimes \textnormal{d}u \quad \text{in } \Om. \label{bound_hessian_h_u}
    \end{align}
    By taking $v=u$ in formula \eqref{formula_hessian} from Proposition \ref{proposition_hessian}, we have 
    \begin{equation}
    \hess^{g} u = \hess^h u + 2 \textnormal{d}u \otimes \textnormal{d}u - |\nabla^{g} u|^2_{g} \, g,
    \end{equation}
    hence together with \eqref{bound_hessian_h_u} we obtain \eqref{bound_hessian_g_u}. This finishes the proof.
\end{proof}

Let us now introduce, for any $\alpha \in \R$ and $\beta > -1$, the function
\begin{align} 
\mathcal{S}_{\alpha,\beta}:(0,+\infty)&\to \R\\
t&\mapsto \int_0^t e^{-2\alpha s} s^\beta \text{d}s,
\end{align}
which is well-defined since $\beta >-1$. In the next lemma we use the estimate \eqref{bound_hessian_h_u} obtained in Lemma \ref{lemma_bound_hessian_g_u} in order to give a sufficient condition for the negative definiteness of the Hessian of $\mathcal{S}_{\alpha,\beta}(u)$.

\begin{lemma} \label{lem_concavity_condition}
Assume we are under the hypotheses of Lemma \ref{lemma_bound_hessian_g_u}. Then, $\textnormal{Hess}^g\mathcal{S}_{\alpha,\beta}(u)$ is negative definite in $\Om$ provided the following inequality holds:
    \begin{equation}\label{concavity_condition}
\frac{\mathcal{S}''_{\alpha,\beta}(u)}{\mathcal{S}'_{\alpha,\beta}(u)}
      +\frac{e^{2u}}{e^{2u}-1}\leq 0
    \qquad\text{in } \Omega.
\end{equation}
\end{lemma}

\begin{proof}
First of all, the formula for the covariant Hessian of a composition gives
\begin{equation}
    \hess^g \mathcal{S}_{\alpha,\beta}(u) = \mathcal{S}'_{\alpha,\beta} (u) \left( \hess^g u + \frac{\mathcal{S}'_{\alpha,\beta}(u)}{\mathcal{S}''_{\alpha,\beta}(u)} \textnormal{d}u \otimes \textnormal{d}u \right).
\end{equation}
From the bound \eqref{bound_hessian_g_u}, this yields
\begin{equation} \label{aux_hess_S}
     \hess^g \mathcal{S}_{\alpha,\beta}(u) < \mathcal{S}'_{\alpha,\beta} (u) \left( \frac{2 e^{2u}-1}{e^{2u}-1} \textnormal{d}u \otimes \textnormal{d}u -   |\nabla^{g} u|^2_{g} \, g + \frac{\mathcal{S}'_{\alpha,\beta}(u)}{\mathcal{S}''_{\alpha,\beta}(u)} \textnormal{d}u \otimes \textnormal{d}u \right).
\end{equation}
Now define
\begin{align}
    \psi(t) := \frac{2e^{2t}-1}{e^{2t}-1}
      + \frac{\mathcal{S}''_{\alpha,\beta}(t)}{\mathcal{S}'_{\alpha,\beta}(t)} \quad \text{for } t>0
\end{align}
and
\begin{align}
     B := \mathcal{S}'_{\alpha,\beta}(u)\left[\psi(u)\textnormal{d}u\otimes\textnormal{d}u
      - |\nabla^g u|_g^2\, g\right],
\end{align}
so that \eqref{aux_hess_S} rewrites as
\begin{equation}
    \hess^g\mathcal{S}_{\alpha,\beta}(u)< B.
\end{equation}
Next, since \eqref{concavity_condition} is equivalent to
\begin{equation}
    \psi(u)-1 \leq  0 \quad \text{in } \Om,
\end{equation}
for any $p\in \Omega$ and for any $Z \in T_p \Omega$ we have that
\begin{align}
    B(Z,Z)
    &= \mathcal{S}'_{\alpha,\beta}(u)\,\big(\psi(u)-1\big)\,(\textnormal{d}u(Z))^2
      - \mathcal{S}'_{\alpha,\beta}(u)\Big[|\nabla^g u|_g^2\,|Z|_g^2
      - (\textnormal{d}u(Z))^2\Big] \notag\\
    &\leq \mathcal{S}'_{\alpha,\beta}(u)\,\big(\psi(u)-1\big)\,(\textnormal{d}u(Z))^2\\
    &\leq 0,
    \label{B_bound}
\end{align}
where we used the Cauchy-Schwarz inequality $(\textnormal{d}u(Z))^2=g(\nabla^g u,Z)^2\leq|\nabla^g u|_g^2|Z|_g^2$. This finishes the proof.
\end{proof}

To follow, we show that the concavity condition on $\mathcal{S}_{\alpha,\beta}(u)$ stated in Lemma \ref{lem_concavity_condition} translates into finding some admissible pairs $(\alpha, \beta) \in \R \times (-1, \infty)$ satisfying certain conditions.

\begin{lemma}\label{Lem_admissible alpha and beta}
Assume we are under the hypotheses of Lemma \ref{lemma_bound_hessian_g_u}. Then, the inequality \eqref{concavity_condition} holds provided 
\begin{equation}
   (\alpha,\beta)\in \mathfrak{B}_\Omega:=\left\{(\alpha,\beta)\in \R^2\ :\ -1<\beta\leq -\frac{1}{2}\ \text{and}\ \alpha\geq \sup_{\Omega} J_\beta(u)\right\},
\end{equation}
where
\begin{align}
    J_\beta:(0,+\infty)&\to \R\\ t&\mapsto \frac{1}{4}(1+ \coth t) + \frac{\beta}{2t}.
\end{align}
In particular,
\begin{align}
    \left[\frac{1}{2},+\infty\right)\times \left(-1,-\frac{1}{2}\right] \subseteq \mathfrak{B}_\Omega.
\end{align}
\end{lemma}

\begin{proof}
    First of all, it is easy to compute that
    \begin{equation}
        \frac{\mathcal{S}''_{\alpha,\beta}(u)}{\mathcal{S}'_{\alpha,\beta}(u)} = -2\alpha + \frac{\beta}{u}
    \end{equation}
and
\begin{equation}
      \frac{e^{2u}}{e^{2u}-1} = \frac{1}{2}(1+ \coth u).
\end{equation}
Define
\begin{equation}
    J_\beta(t):= \frac{1}{4}(1+ \coth t) + \frac{\beta}{2t},
\end{equation}
and note that inequality \eqref{concavity_condition} is equivalent to
\begin{equation} \label{inequality_alpha}
    \alpha \geq \sup_{t \in (0,M]} J_\beta(t),
\end{equation}
where $M:=\max_{\overline{\Omega}} u$. As a consequence, it is necessary that
\begin{align}
    \sup_{t \in (0,M]} J_\beta(t)<+\infty,
\end{align}
which is equivalent to requiring $\beta \leq -\frac{1}{2}$. Together with the condition for the integrability of $\mathcal{S}_{\alpha, \beta}$ in \eqref{S_alpha_beta}, the admissible range for $\beta$ is constrained to 
\begin{align}
   -1< \beta\leq -\frac{1}{2}.
\end{align}
This proves the first part of the lemma.

Let us notice that, for $\beta\in \left(-1,-\frac{1}{2}\right]$, $J_\beta$ is strictly increasing in $(0, \infty),$ hence
\begin{align}
    \sup_{t \in (0,M]} J_\beta(t)=J_\beta(M) = \frac{1}{4}\left(1+ \coth M + \frac{2\beta}{M}\right).
\end{align}
Thus the admissible range for $\alpha$ is constrained to
\begin{align}
  J_\beta(M) \leq \alpha < + \infty,
\end{align}
with $J_\beta(M)< \frac{1}{2}$ for every admissible $\beta$. This proves the second part of the Lemma.
\end{proof}

\begin{remark}
It is important to recall that the maximum of the \emph{torsion function} $u$ in a bounded, smooth horoconvex domain $\Om \subset (\H^2, g)$ is at most that of the \emph{torsion function} associated to a geodesic ball with the same diameter $\operatorname{diam} (\Om)$. Hence, it can be estimated from above in terms of a quantity which is monotone increasing with respect to $\operatorname{diam} (\Om)$. As a consequence, from Lemma \ref{Lem_admissible alpha and beta} one has that for any fixed $(\alpha, \beta)$ satisfying
    \begin{align}
        \alpha>\begin{cases}
            \frac{1}{4} & \text{if } \beta=-\frac{1}{2}\\ -\infty & \text{if } -1<\beta<-\frac{1}{2}
        \end{cases}
    \end{align}
there exists a (sufficiently small) domain for which the pair $(\alpha,\beta)$ is admissible.
\end{remark}

We conclude this subsection by showing the power-concavity of the \emph{torsion function} $u$ holds for suitable powers $p \in \left(0, \frac12\right)$ under the assumption that the value of the maximum of $u$ in $\overline{\Omega}$ is below a certain (explicit) threshold.

\begin{corollary}\label{corollary_lambert}
    Let $\Om \subset (\H^2, g)$ be a bounded, smooth, horoconvex domain and let $u \in C^\infty(\overline \Om)$ be the solution of \eqref{BVP0}. Set $M:= \max_{\overline \Om} u$ and let $0 < p < \frac{1}{2}.$ Then $u^p$ is concave in $\Om$ provided
    \begin{equation} \label{eq_Mp}
        0 < M \leq \widehat{M}_{p}:= 1-p + \frac{1}{2} W_0 \left( 2(p-1) e^{2(p-1)} \right), 
    \end{equation}
    where $W_0$ is the principal branch of the Lambert function $W.$
\end{corollary}

\begin{proof}
    We first note that setting $\alpha = 0$ in \eqref{S_alpha_beta} gives
    \begin{equation}
        \mathcal{S}_{0, \beta}(t) = \int_0^t s^\beta ds = \frac{t^{\beta + 1}}{\beta + 1},
    \end{equation}
    and so, by defining $p := \beta + 1,$ the concavity of $\mathcal{S}_{0, \beta}(u)$ is equivalent to the concavity of $u^p$. We thus investigate the concavity of $\mathcal{S}_{0,\beta}(u).$
    
    Recall that, from Lemmas \ref{lem_concavity_condition} and \ref{Lem_admissible alpha and beta}, $\mathcal{S}_{0,\beta}(u)$ is concave in $\Om$ provided
    \begin{align}\label{eq_admissible beta}
        \begin{cases}\quad 0 \geq \sup_{\Om} J_\beta(u) = J_\beta(M)\\ -1<\beta \leq -\frac{1}{2}\end{cases} \quad \, \Longleftrightarrow \quad \,
        -1<\beta \leq -\frac{M}{2} (1+\coth M),
    \end{align}
    where we used that, for any $M>0$,
    \begin{align}
        F(M):=-\frac{M}{2}(1+\coth M) <  -\frac{1}{2}.
    \end{align}
    Since the function $F$ is decreasing in $(0,+\infty)$ and $F\to -\frac{1}{2}$ as $M\to 0^+$, any fixed $-1< \beta <-\frac{1}{2}$ is admissible (i.e. satisfies the compatibility condition \eqref{eq_admissible beta}) as long as $0< M \leq M_\beta,$ where $M_\beta$ is the unique solution to the nonlinear equation
    \begin{equation}\label{App0_Cor_Lambert}
        F(M_\beta) = \beta.
    \end{equation}
    To solve \eqref{App0_Cor_Lambert}, we first rewrite the above equation as 
    \begin{align}
        -\frac{M_\beta}{2} \left( 1 + \frac{e^{M_\beta}+e^{-M_\beta}}{e^{M_\beta}-e^{-M_\beta}} \right) = \beta \qquad
        \iff \qquad  e^{-2 M_\beta} = \frac{M_\beta+ \beta }{\beta}.
    \end{align}
    Setting $y:= 2M_\beta + 2\beta,$ the equation becomes
    \begin{equation} \label{equation_lambert}
        2 \beta e^{2 \beta} = y e^y.
    \end{equation}
    The continuous map $y \mapsto ye^y$ strictly decreases from $0$ to $-1/e$ on $(-\infty, -1],$ while it strictly increases from $-1/e$ to $0$ on $[-1,0].$ Moreover, $-1<\beta < -\frac{1}{2}$ yields $-\frac{1}{e} < 2 \beta e^{2\beta} < 0$. Hence, there is exactly one solution of \eqref{equation_lambert} in each of the intervals $(-\infty, -1)$ and $(-1,0).$ Note these are the only solutions, as $\beta=-1$ is not admissible and $ye^y \geq 0 > 2\beta e^{2\beta}$ for $y \geq 0.$ Thus the real branches $W_0$ and $W_{-1}$ of the Lambert $W$ function give that
    \begin{equation}
        y = W_{-1}(2 \beta e^{2\beta}) = 2 \beta \in (-\infty,-1)
    \end{equation}
    or
    \begin{equation}
        \qquad \, y = W_0(2\beta e^{2\beta}) \in (-1,0).
    \end{equation}
    The first solution gives $M_\beta = 0,$ which does not allow us to obtain any nontrivial interval $[0,M]$, whilst the second gives
    \begin{equation}
        y > -1 > 2\beta \qquad \Longrightarrow \qquad M_\beta = \frac{y-2\beta}{2} > 0.
    \end{equation}

    Therefore, we deduce that for fixed $-1<\beta < -\frac12,$ $\mathcal{S}_{0,\beta}(u)$  is concave in $\Om$ provided 
    \begin{equation}
        0 < M \leq M_\beta = \frac{W_0(2\beta e^{2\beta}) - 2 \beta}{2}.
    \end{equation}
    By taking $\beta= p-1$ and defining $\widehat M_p := M_{p-1},$ the result then follows.
\end{proof}

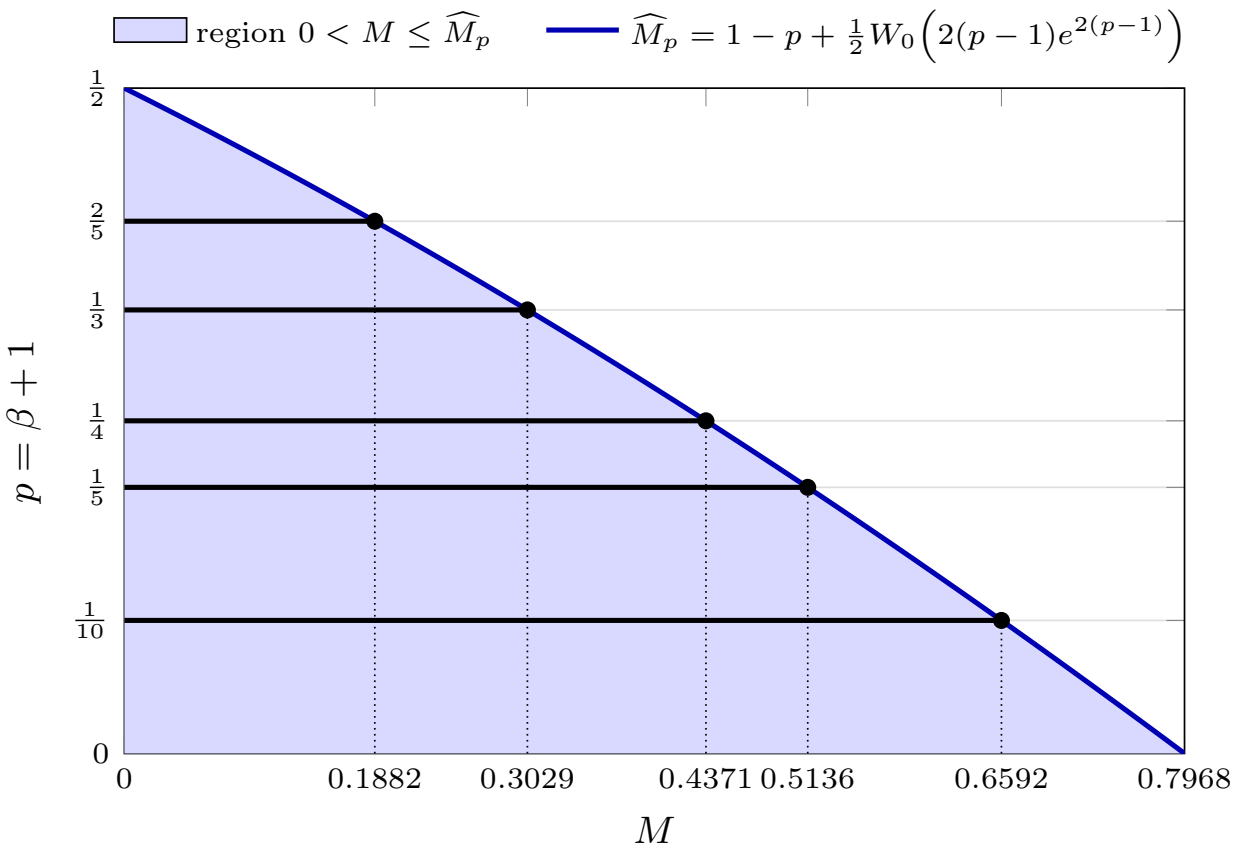
\begin{figure}[ht!] 
\begin{center}
 \begin{tikzpicture}[scale=0.8]
 \begin{axis}[
   x=11cm, y=11cm,   
   ticklabel style={font=\scriptsize},
   label style={font=\small},
   xmin=0, xmax=0.7968, ymin=0, ymax=0.5,
   xlabel={$M$}, ylabel={$p=\beta+1$},
   xtick={0,0.1882,0.3029,0.4371,0.5136,0.6592,0.7968},
   xticklabels={$0$,$0.1882$,$0.3029$,$0.4371$,$0.5136$,$0.6592$,$0.7968$},
   ytick={0,0.1,0.2,0.25,0.33333,0.4,0.5},
   yticklabels={$0$,$\frac{1}{10}$,$\frac{1}{5}$,$\frac{1}{4}$,$\frac{1}{3}$,$\frac{2}{5}$,$\frac{1}{2}$},
   ymajorgrids, grid style={gray!25},
   legend style={font=\scriptsize, at={(0.5,1.03)}, anchor=south, draw=none,
     legend columns=2, /tikz/every even column/.append style={column sep=1em}},
 ]
 \addplot[fill=blue!15, draw=none, area legend] coordinates {(0,0) (0.79681,0.00000) (0.78336,0.01000) (0.76984,0.02000) (0.75625,0.03000) (0.74260,0.04000) (0.72888,0.05000) (0.71509,0.06000) (0.70123,0.07000) (0.68729,0.08000) (0.67328,0.09000) (0.65919,0.10000) (0.64502,0.11000) (0.63077,0.12000) (0.61643,0.13000) (0.60201,0.14000) (0.58751,0.15000) (0.57291,0.16000) (0.55822,0.17000) (0.54344,0.18000) (0.52856,0.19000) (0.51359,0.20000) (0.49850,0.21000) (0.48332,0.22000) (0.46803,0.23000) (0.45263,0.24000) (0.43711,0.25000) (0.42148,0.26000) (0.40572,0.27000) (0.38985,0.28000) (0.37384,0.29000) (0.35771,0.30000) (0.34144,0.31000) (0.32503,0.32000) (0.30848,0.33000) (0.29178,0.34000) (0.27493,0.35000) (0.25792,0.36000) (0.24075,0.37000) (0.22342,0.38000) (0.20591,0.39000) (0.18822,0.40000) (0.17035,0.41000) (0.15228,0.42000) (0.13402,0.43000) (0.11555,0.44000) (0.09687,0.45000) (0.07797,0.46000) (0.05885,0.47000) (0.03948,0.48000) (0.01987,0.49000) (0.00995,0.49500) (0,0.5)} -- cycle;
 \addlegendentry{region $0<M\leq\widehat M_p$}
 \addplot[blue!70!black, very thick, smooth] coordinates {(0.79681,0.00000) (0.78336,0.01000) (0.76984,0.02000) (0.75625,0.03000) (0.74260,0.04000) (0.72888,0.05000) (0.71509,0.06000) (0.70123,0.07000) (0.68729,0.08000) (0.67328,0.09000) (0.65919,0.10000) (0.64502,0.11000) (0.63077,0.12000) (0.61643,0.13000) (0.60201,0.14000) (0.58751,0.15000) (0.57291,0.16000) (0.55822,0.17000) (0.54344,0.18000) (0.52856,0.19000) (0.51359,0.20000) (0.49850,0.21000) (0.48332,0.22000) (0.46803,0.23000) (0.45263,0.24000) (0.43711,0.25000) (0.42148,0.26000) (0.40572,0.27000) (0.38985,0.28000) (0.37384,0.29000) (0.35771,0.30000) (0.34144,0.31000) (0.32503,0.32000) (0.30848,0.33000) (0.29178,0.34000) (0.27493,0.35000) (0.25792,0.36000) (0.24075,0.37000) (0.22342,0.38000) (0.20591,0.39000) (0.18822,0.40000) (0.17035,0.41000) (0.15228,0.42000) (0.13402,0.43000) (0.11555,0.44000) (0.09687,0.45000) (0.07797,0.46000) (0.05885,0.47000) (0.03948,0.48000) (0.01987,0.49000) (0.00995,0.49500) (0,0.5)};
 \addlegendentry{$\widehat M_p=1-p+\tfrac{1}{2} W_0\!\left(2(p-1)e^{2(p-1)}\right)$}
 \foreach \p/\m in {0.1/0.6592, 0.2/0.5136, 0.25/0.4371, 0.33333/0.3029, 0.4/0.1882}{
   \edef\tmp{\noexpand\draw[very thick] (axis cs:0,\p) -- (axis cs:\m,\p);
     \noexpand\draw[densely dotted] (axis cs:\m,0) -- (axis cs:\m,\p);
     \noexpand\fill (axis cs:\m,\p) circle (2pt);}\tmp
 }
 \end{axis}
 \end{tikzpicture}
 \end{center}
 \caption{For each $0<p<\frac12$, $u^p$ is concave in $\Om$ provided $0 < M \leq \widehat{M}_p$.}  \label{figure_M_interval}
 \end{figure}

\begin{remark}
We stress that the function $p\mapsto \widehat{M}_p$ in Corollary \ref{corollary_lambert} is bounded above in $\left(0,\frac{1}{2}\right)$ by 
\begin{equation}
    \widehat{M}_0=\frac{W_0(-2e^{-2}) + 2}{2} \approx 0.7968.
\end{equation}
In Figure \ref{figure_M_interval} below we plot the admissible interval $0<M\leq\widehat M_p$ for each fixed $0<p<\frac{1}{2}.$ 
\end{remark}

\subsection{Proof of Theorem \ref{MAIN_CONF} and Corollary \ref{corollary_power_concavities}}

Using the results presented in this section, we are finally in a position to prove Theorem \ref{MAIN_CONF} and Corollary \ref{corollary_power_concavities}.

\begin{proof}[Proof of Theorem \ref{MAIN_CONF}]
Using the conformal map $\text{id}:(\overline{\Omega},g)\to(\overline{\Omega},h)$ and the global isometry $F:(\overline{\Omega},h)\to (\overline{D},g^{\R^2})$ constructed in Section \ref{section_preliminaries}, we translate the torsion problem \eqref{BVP0} in $\Om$ into the planar Liouville problem \eqref{BVP_Liouville} in the bounded, smooth, uniformly convex domain $D \subset (\R^2, g^{\R^2}).$ By Theorem \ref{theorem_arcosh} and Remark \ref{remark_li_xu}, the solution $U \in C^\infty(D)$ of \eqref{BVP_Liouville} is such that $\operatorname{arcosh} (e^{-U/2})$ has negative definite Hessian in $D$. Thus, by Lemmas \ref{lemma_bound_hessian_g_u}, \ref{lem_concavity_condition} and \ref{Lem_admissible alpha and beta} we conclude that the Hessian of $\mathcal{S}_{\alpha, \beta}(u)$ is negative definite in $\Om$ for any choice of $(\alpha, \beta) \in \mathfrak{B}_\Om$. In particular, $\mathcal{S}_{\alpha, \beta}(u)$ is strictly concave for any such a choice. This completes the proof.
\end{proof}

\begin{proof}[Proof of Corollary \ref{corollary_power_concavities}]
    Let $R:=\frac{1}{2}\textnormal{diam}(\Omega)$ and let $\mathbb{B}=B_R(p_0)$ be a geodesic ball of radius $R$ such that $\Omega \subset B_R(p_0)$. Without loss of generality we can assume $p_0=0$.

    Let $v$ be the solution to \eqref{BVP0} in $\mathbb{B}$, whose explicit expression is given by
    \begin{align}
        v(X,Y)=v(r)=2\ln\left(\frac{\cosh\left(R/2\right)}{\cosh\left(r/2\right)}\right)
    \end{align}
    where $r:=\sqrt{X^2+Y^2}$.

    By the strong maximum principle, we have that the function $w:=u-v$ satisfies
    \begin{align}
        \begin{cases}
            -\Delta w=0 & \text{in } \Omega, \\ \quad  \; \, \, w\geq 0 & \text{on } \partial \Omega,
        \end{cases}
    \end{align}
    which gives $w\geq 0$ in $\Omega$. Hence $v\geq u$ in $\overline{\Omega}$, and so, using the notation of Corollary \ref{corollary_lambert},
    \begin{align}
        \max_{\overline{\Omega}} v\geq M:=\max_{\overline{\Omega}} u.
    \end{align}
    On the other hand, $\max_{\overline{\Omega}} v=v(0)$ and thus
    \begin{align}\label{app0_cor_power concavities}
        M\leq 2\ln \left(\cosh\left(\frac{R}{2}\right)\right).
    \end{align}
    By the assumption,
    \begin{align}
        R\leq 2\operatorname{arcosh}\left(e^{\widehat{M}_p/2}\right),
    \end{align}
    which is equivalent to
    \begin{align}\label{app1_cor_power concavities}
        2\ln \left(\cosh\left(\frac{R}{2}\right)\right) \leq \widehat{M}_p.
    \end{align}
    Putting together \eqref{app0_cor_power concavities} and \eqref{app1_cor_power concavities}, we get $M\leq \widehat{M}_p$. By Corollary \ref{corollary_lambert}, the claim follows.
\end{proof}


\section{The counterexample and the proof of Theorem \ref{MAIN_COUNTER}} \label{section_COUNTER}

This section is aimed to present the construction of a class of geodesically convex, non-horoconvex domains for which the \emph{torsion function} possesses at least one superlevel set which is not geodesically convex. Throughout the proof, $\H^2 := (\H^2,g)$ is the Poincaré disk model of the hyperbolic plane endowed with the metric $g=\frac{4}{1-X^2-Y^2} g^{\R^2}$, where $g^{\R^2}=\textnormal{d}X^2 + \textnormal{d}Y^2$ is the Euclidean metric in $\R^2.$

\subsection{Construction of the torsion function and the candidate domain}

The first step consists in exhibiting the smooth radial solutions of the torsion equation $-\Delta^g u = 1$ in $\H^2$. For this purpose, set $z=X^2+Y^2$ and write $u(X,Y) = U(z).$ By recalling that $\Delta^g = \frac{(1-z)^2}{4} \Delta^{g^{\R^2}},$ we get that the torsion equation for radially symmetric functions of $\H^2$ (i.e. depending only on $z$) is equivalent to the second order ODE
\begin{align}
    \left(z U'(z) \right)' = -\frac{1}{(1-z)^2} \quad \text{for } 0 <z<1,
\end{align}
and after integrating it twice we obtain the general radial solution
\begin{equation}
    U(z) = \log(1-z) + c\log z + b,
\end{equation}
where $b, c \in \R$. For the solution to be regular at the origin, we impose $c=0$. The smooth radial solutions of $-\Delta^g u = 1$ are then uniquely determined up to the additive constant $b$. Afterwards, we perturb the radial solution by the harmonic function $a(X^2-Y^2),$ where $a \in \R$, and choose $b>0$ so that the perturbed solution has a non-empty positivity set. Thus, for $a \in \R$ and $b>0$,
\begin{equation}
\label{torsion_counterexample}
    \boxed{u(X,Y) := \log(1-X^2-Y^2) + a(X^2-Y^2) + b} 
\end{equation}
 is a global solution to the torsion equation $-\Delta^g u = 1$ in $\H^2.$
 
\smallskip
We define the candidate domain as
\begin{equation} \label{candidate_domain}
    \boxed{ \Om_{a,b} := \{(X,Y) \in \H^2 \; \big| \; u(X,Y) > 0 \}.
    }
\end{equation}
In the next lemma we establish some basic properties for $u$ and $\Om_{a,b}$.

\begin{lemma} \label{lemma_counter_domain}
Fix any $a \in \R$ and $b>0$ and denote by $u$ the function defined in \eqref{torsion_counterexample}. The following properties hold:
\begin{enumerate}
    \item $\Om_{a,b}$ is a  bounded, smooth domain, geodesically starshaped about the origin;
    \item $u \in C^{\infty} (\overline{\Om_{a,b}})$ is the unique solution of \eqref{BVP0} on $\Om_{a,b}.$
\end{enumerate}
\end{lemma}

\begin{proof}
    First, $\Om_{a,b}$ is non-empty since $u(0,0) = b > 0.$ To show it is bounded, note 
    \begin{align} \label{upper_bound_u}
        0 < u(X,Y) &\leq \log(1 + X^2 + Y^2) + |a| + b \quad \forall (X,Y) \in \Om_{a,b}
    \end{align}
    and hence 
    \begin{equation}
        \overline {\Om_{a,b}} = \{X^2 + Y^2 \leq 1 + e^{-(|a|+b)}\} \Subset \{ X^2 + Y^2 < 1 \}.
    \end{equation}

    Clearly, $\Om_{a,b}$ is open since it is the superlevel set of a continuous function. To show the connectedness, it suffices to prove that $\Om_{a,b}$ is geodesically starshaped about the origin, as this implies path-connectedness, and hence connectedness. Fix $p \in (X,Y) \in \Om_{a,b} \setminus \{ 0,0 \}$ and consider the (non-affine) hyperbolic geodesic segment joining the origin to $p,$
    \begin{align}
        \gamma : [0,1] &\to \R \\
        t &\mapsto tp.
    \end{align}
    We prove that $u \circ \gamma(t) = u(tp) > 0$ for every $t \in [0,1].$ Set $z= X^2+Y^2 < 1$ and write $1-t^2z = (1-t^2) + t^2(1-z).$ Since $s \mapsto \log s$ is concave in $(0,\infty),$
    \begin{equation}
        \log(1-t^2z) \geq (1-t^2) \log 1 + t^2 \log(1-z) = t^2\log(1-z).
    \end{equation}
    Hence, for every $t \in [0,1],$ we have that
    \begin{align}
        u(tp) &= \log(1-t^2z) + t^2a(X^2-Y^2) + b + t^2b -t^2b \\
        &\geq t^2 \left[ \log(1-z) + a(X^2-Y^2) + b \right] + (1-t^2)b \\
        &= t^2 u(p) + (1-t^2) \, u(0,0)  \label{inequality_u_radial} \\
        &>0,
    \end{align}
    as desired. Thus $\Om_{a,b}$ is geodesically starshaped about the origin.

    We now prove that $\Om_{a,b}$ is smooth. For this, fix $p \in \partial \Om_{a,b}.$ Since $\Om_{a,b}$ is bounded, then by continuity, $\partial \Om_{a,b} \subseteq u^{-1}(0)$ and hence $p \in u^{-1}(0).$ Moreover, we may choose $\varepsilon > 0$ sufficiently small such that $(1+\varepsilon)|p|<1,$ and so $t \mapsto u(tp)$ is smooth on $(1-\varepsilon, 1+\varepsilon).$ By inequality \eqref{inequality_u_radial} and $u(p) = 0,$ for every $t \in (1-\varepsilon, 1)$,
    \begin{align}
        u(tp) \geq (1-t^2)b + t^2 u(p) = (1-t^2)b
    \end{align}
    which implies
    \begin{align}
        \frac{u(p) - u(tp)}{1-t} &\leq -(1+t) b \quad \forall \,t \in (1-\varepsilon, 1).
    \end{align}
    Passing to the limit as $t \to 1,$ this yields
    \begin{align}
         \textnormal{d}_pu\left( X \, \partial_X \big|_p + Y\, \partial_Y\big|_p\right)= \frac{\textnormal{d}}{\textnormal{d}t} u(tp)  \leq -2b <0.
    \end{align}
    In particular, $\textnormal{d}u(p) \neq 0$ at $p \in u^{-1}(0).$ By continuity, there is an open neighbourhood $U \subset \H^2$ of $p \in \partial \Om_{a,b} \subseteq u^{-1}(0)$ on which $\textnormal{d}u \neq 0$. Hence $0$ is a regular value of $u\big|_U.$ By the Regular Level Set Theorem (see \cite[Corollary 5.14]{LEE_SM}), $U \cap u^{-1}(0)$ is a smooth embedded curve. For each $q \in U \cap u^{-1}(0),$ we have $u(tq) \geq (1-t^2)b$ for $0 \leq t <1,$ thus $tq \in \Om_{a,b}$ and $tq \rightarrow q$ as $t \to 1.$ Since $u(q)=0,$ $q \in \partial \Om_{a,b}.$ Together with $\partial \Om_{a,b} \subseteq u^{-1}(0),$ in a neighbourhood of $p$ we have that the boundary coincides with a smooth embedded curve. By the arbitrariness of our choice of $p \in \partial \Om_{a,b},$ it follows that $\partial \Om_{a,b}$ is smooth. Finally, the smoothness and the uniqueness of $u$ in $\Om_{a,b}$ follow by standard theory of elliptic PDEs in bounded, smooth domains. This finishes the proof.
\end{proof}

\subsection{Uniform convexity and non-horoconvexity of the candidate domain}
We now restrict the choice of the parameters $a \in \R$ and $b>0$ in order to get a uniformly convex and non-horoconvex domain $\Om_{a,b}$. We start by proving two technical lemmas. The first, Lemma \ref{Lemma_hessian_counter_negdef}, is aimed to show that the Hessian of $u$ is negative definite in an annulus centered at the origin, provided that $a > 1$ and $b>0$. The second one, Lemma \ref{lemma_counter_boundary_between}, states that, up to restricting $a$ and $b$, the boundary $\partial \Om_{a,b}$ is contained in the aforementioned annular region. As a consequence, in Lemma \ref{lemma_counter_GC_notHC} we fnally get the uniform convexity and non-horoconvexity of $\Om_{a,b}$ for the ranges of values $a$ and $b$ provided in Lemma \ref{lemma_counter_boundary_between}.

\begin{lemma} \label{Lemma_hessian_counter_negdef}
    Assume $a>1,$ $b > 0,$ and let $u$ be given by \eqref{torsion_counterexample}. Then, $\hess^g u$ is negative definite at every point $(X,Y) \in \H^2$ satisfying 
    \begin{equation} \label{z_annulus}
        \frac{a-1}{3a} < X^2+Y^2 < \frac{a+1}{3a}.
    \end{equation}
\end{lemma}

\begin{proof}
    Set $z:= X^2 + Y^2 < 1.$ In the Poincaré disk $(\H^2, g)$, let $g^{\R^2} = \textnormal{d} X^2 + \textnormal{d} Y^2$ be the Euclidean metric in $\R^2$ and write 
    \begin{equation}
        g= \frac{4}{(1-z)^2} g^{\R^2} = e^{2\phi} g^{\R^2}, \quad \phi = \log \frac{2}{1-z}.
    \end{equation}
    Note that both $\phi$ and $u$ are smooth functions in $\H^2.$ Moreover, some straightforward computations give that
\begin{align} \label{differential_phi}
    \textnormal{d}\phi &= \frac{2}{1-z} (X \,\textnormal{d}X + Y \, \textnormal{d}Y), \\ \textnormal{d}u &= -\textnormal{d}\phi + 2a(X \,\textnormal{d}X - Y \,\textnormal{d}Y), \label{differential_u}\\
    \hess^{g^{\R^2}} u&=  \begin{bmatrix}
        2a - \displaystyle\frac{2}{1-z}-\displaystyle\frac{4X^2}{(1-z)^2} & -\displaystyle\frac{4XY}{(1-z)^2} \\
        \displaystyle\frac{4XY}{(1-z)^2} &  -2a - \displaystyle\frac{2}{1-z}-\displaystyle\frac{4Y^2}{(1-z)^2}
    \end{bmatrix}. \label{euclidean_hessian_u}
\end{align} 
Fix a point $p = (X,Y) \in (\H^2,g)$ such that \eqref{z_annulus} holds and a non-zero vector $\zeta =\xi \,\partial_X\big|_p + \eta \, \partial_Y \big|_p \in T_p \H^2.$ By using \eqref{differential_u}, \eqref{differential_phi} and \eqref{euclidean_hessian_u}, at $p$ we compute
\begin{align}
\textnormal{d}_p\phi(\zeta)&= \frac{2}{1-z}(X\xi + \eta Y),\label{differential_phi_p}\\
    \textnormal{d}_pu(\zeta) &= -\frac{2}{1-z} (X \xi +Y\eta)+ 2a(X\xi-Y\eta), \label{differential_u_p}\\
    \quad \hess^{g^{\R^2}} u (\zeta, \zeta) (p) &= 2a(\xi^2 - \eta^2) - \frac{2}{1-z}(\xi^2 + \eta^2) - \frac{4}{(1-z)^2}(X \xi + Y \eta)^2. \label{eu clidean_hessian_u_p}
\end{align}
By Proposition \ref{proposition_hessian}, under the conformal change of metric $g=e^{2\phi}g^{\R^2}$, we have
    \begin{equation} \label{aux_hessian_conformal}
        \hess^g u = \hess^{g^{\R^2}} u -  \textnormal{d}u \otimes \textnormal{d}\phi - \textnormal{d}\phi \otimes \textnormal{d}u + g(\textnormal{d}u, \textnormal{d}\phi) \, g.
    \end{equation}
By substituting \eqref{differential_phi}, \eqref{differential_u} and \eqref{differential_phi_p}, \eqref{differential_u_p}, \eqref{eu clidean_hessian_u_p} into \eqref{aux_hessian_conformal}, at $p$ we have 
\begin{align}
     \hess^g u (\zeta, \zeta)(p) &=
    \frac{2}{1-z} \left[ a(1-3z)(\xi^2 - \eta^2) - (\xi^2 + \eta^2) \right] - \frac{4}{(1-z)^2} (Y \xi - X \eta)^2. 
\end{align} 
The last term above is nonpositive and, by hypothesis, $p =(X,Y) \in \H^2$ satisfies $\frac{a-1}{3a} < X^2+Y^2 < \frac{a+1}{3a}$. Hence we obtain that
\begin{align}
         \hess^g u (\zeta, \zeta)(p)  &\leq \frac{2}{1-z} \left[ \left( -1 + a(1-3z) \right)\xi^2 + \left(-1-a(1-3z) \right) \eta^2\right] < 0, 
\end{align}
from which the claim follows.
\end{proof}

\begin{lemma} \label{lemma_counter_boundary_between}
    Assume $a>1$ and $b>0$ satisfy
    \begin{align} 
        1 &< a < a^* \approx 1.2598, \label{counterexample_a_range} \\
        \frac{a-1}{3} + \log \left( \frac{3a}{2a+1}\right) &< b < -\frac{a+1}{3} + \log  \left( \frac{3a}{2a-1}\right). \label{counterexample_b_range}
    \end{align}
    Then, $\partial \Om_{a,b} = \{ u=0 \}$ is contained in the annular region defined by \eqref{counterexample_b_range}.
\end{lemma}

\begin{proof}
    For $a>1,$ we notice that the interval in \eqref{aux_annulus} is non-empty if and only if
    \begin{align}
        \left[ -\frac{a+1}{3} + \log \left( \frac{3a}{2a-1} \right)   \right] - 
        \left[ \frac{a-1}{3} + \log \left( \frac{3a}{2a+1} \right)   \right] &> 0 \\
        \iff \quad -\frac{2a}{3} + \log \left( \frac{2a+1}{2a-1}\right) &> 0.
    \end{align}
    The map
    \begin{align}
        J: (1, \infty) &\to \R \\
                a &\mapsto -\frac{2a}{3} + \log \left( \frac{2a+1}{2a-1}\right),
    \end{align} 
    is continuous and decreasing in $(1, \infty),$ hence
    \begin{equation}
        \sup_{a>1} J(a) = J(1) = \log 3 - \frac23 > 0.
    \end{equation}
    Moreover, $J(a)\to -\infty$ as $a\to +\infty$. Thus, there exists a unique $1 <a^* \approx 1.2598$ such that $J(a^*) = 0$. Since $a>1,$ $-az \leq a(X^2-Y^2) \leq az.$ Hence, for $(X,Y) \in \{X^2+Y^2 <1 \}$, there holds
    \begin{equation} \label{aux_annulus}
    \log(1-z) + b - az \leq u(X,Y) \leq \log(1-z) + b + az.
    \end{equation}
    By substituting $z=\frac{a-1}{3a}$ in \eqref{aux_annulus} and using the condition $\frac{a+1}{3} + \log \left( \frac{3a}{2a+1} \right) < b$ from hypothesis \eqref{counterexample_b_range}, we obtain that
    \begin{equation} \label{aux_inner_circle}
       0 < \log\left(\frac{2a+1}{3a}\right) + b + \frac{1-a}{3} \leq u(X,Y) \qquad \text{on } \left\{z=\frac{a-1}{3a}\right\}.
    \end{equation}
    Similarly, by substituting $z=\frac{a+1}{3}$ in \eqref{aux_annulus} and using the condition $b < -\frac{a+1}{3} + \log \left( \frac{3a}{2a-1} \right)$ from hypothesis \eqref{counterexample_b_range}, we get that
    \begin{equation} \label{aux_outer_circle}
    u(X,Y) \leq \log \left( \frac{2a-1}{3a}\right) + b + \frac{a+1}{3} < 0 \qquad \text{on } \left\{z=\frac{a+1}{3a} \right\}.
    \end{equation}
    By \eqref{aux_inner_circle}, \eqref{aux_outer_circle} and the continuity of $u$ in $\{ X^2+Y^2 <1 \},$ the claim follows.    
\end{proof}

We may finally prove the convexity properties mentioned at the beginning of the subsection.

\begin{lemma} \label{lemma_counter_GC_notHC}
    Assume $a>1$ and $b>0$ satisfy \eqref{counterexample_a_range} and \eqref{counterexample_b_range}. Then, $\Om_{a,b}$ is a uniformly convex, non-horoconvex domain. 
\end{lemma}

\begin{proof}
    We first show that $\Om_{a,b}$ is uniformly convex. For this, it suffices to prove the existence of some $\kappa_0 > 0$ such that the geodesic curvature $\kappa_g$ of $\partial \Om_{a,b}$ satisfies
    \begin{equation}
        \kappa_g(p) \geq \kappa_0 > 0 \quad \forall p \in \partial \Om_{a,b}.
    \end{equation}
    Fix $p \in \partial \Om_{a,b}.$ Let $\gamma:(-\varepsilon, \varepsilon) \to \partial \Om_{a,b}$ by a smooth curve parametrized by arc-length, with $\gamma(0) = p$ and $\tau = \gamma'(0) \in T_p \partial \Om_{a,b}$ a unit tangent vector to $\partial_{\Om_{a,b}}$ at $p$. Denote by $\nu$ the outward unit normal vector to $\partial \Om_{a,b}$ at $p$. Then,
    \begin{equation} \label{kappa_boundary}
        \kappa_g(p) = -\frac{\hess^g u(\tau, \tau) (p)}{|\nabla^g u(p)|_g}.
    \end{equation}
    Since $\partial \Om_{a,b}$ is compact and $u$ is continuous, at $p \in \partial \Om$ we have 
    \begin{equation}
        |\nabla^g u(p)|_g \leq \max_{\partial \Om_{a,b}} |\nabla^g u|_g =: m,
    \end{equation}
    whilst by Lemma \ref{Lemma_hessian_counter_negdef} we have
    \begin{equation}
        \hess^g u (\tau, \tau)  (p)\leq \max_{\partial \Om_{a,b}} \hess^g u (\tau, \tau) =: M < 0.
    \end{equation}
    Therefore, putting together the two relations above with \eqref{kappa_boundary}, we deduce
    \begin{equation}
        \kappa_g (p) \geq  -\frac{M}{m} =: \kappa_0 > 0.
    \end{equation}    

    We now show that $\Om_{a,b}$ is not horoconvex. For this, it suffices to prove the existence of a point $q \in \partial \Om_{a,b}$ such that $\kappa_g(q) < 1.$ Since $a>1,$ we have  $\frac{3a}{2a-1} < 3$ and $-\frac{a+1}{3} < -\frac{2}{3},$ hence $\log\left( \frac{3a}{2a-1}   \right) < \log (3).$ Together with \eqref{counterexample_b_range}, this yields
    \begin{equation} \label{aux_b_bound}
        b < \log (3) - \frac{2}{3}< \frac{1}{2}.
    \end{equation}
    Now let $q = (0, \sqrt z_0) \in \partial \Om_{\a,b}$, for $0< z_0 < 1$, such that
    \begin{equation} \label{aux_uz0}
        u(q) = \log(1-z_0)  a z_0 + b = 0,
    \end{equation}
    and note that
    \begin{equation}
        \log(1-z_0) = - \int_0^{z_0} \frac{dt}{1-t} < -z_0.
    \end{equation}
    Together with \eqref{aux_uz0}, this yields 
    \begin{equation}\label{aux_b_second_bound}
        0 < b - (a+1)<z_0.
    \end{equation}
    Then, using $a>1$, \eqref{aux_b_bound} and \eqref{aux_b_second_bound}, we obtain
    \begin{equation} \label{z0_bound}
        z_0 < \frac{1}{4}.
    \end{equation}
    Since
    \begin{align}
        \partial_X u(q) &= 0, \\
        \partial_Y u(q) &= -2 \sqrt{z_0} \left( \frac{1}{1-z_0} + a > 0 \right),
    \end{align}
    we get that $\tau = \frac{1-z_0}{2} \partial_X$ is tangent to $\partial \Om_{a,b}.$ Moreover, since 
    \begin{equation}
    |\nabla^g u|_g = \frac{1-X^2-Y^2}{2} |\nabla^{g^{\R^2}} u|_{g^{\R^2}},
    \end{equation}
    we have
    \begin{equation}
        |\nabla^g u (q)|_g = \sqrt{z_0} \big( a(1-z_0) + 1 \big).
    \end{equation}
    Thus
    \begin{equation} \label{aux_hessian_bound_z0}
        \hess^g u (\tau, \tau) (q)= \frac{1-z_0}{2} \big(  -1 + a(1-3z_0)\big) - z_0.
    \end{equation}
    Substituting \eqref{aux_hessian_bound_z0} into \eqref{kappa_boundary}, using \eqref{z0_bound} and recalling that $a>1$, we get
    \begin{align}
        \kappa_g(q) 
        &= \frac{1-a + (1+4a)z_0 -3az_0^2}{2 \sqrt {z_0} \big( 1+a(1-z_0) \big)} < \sqrt{z_0} +\frac{1-z_0}{2\sqrt{z_0}} \frac{z_0}{2-z_0} = \sqrt{z_0} \left( \frac{5-3z}{2(2-z)} \right).
    \end{align}
    Since the map $z_0 \mapsto \sqrt{z_0} \left( \frac{5-3z_0}{2(2-z_0)} \right) $ is strictly increasing in $(0, \frac{1}{4}),$ by \eqref{z0_bound} we conclude
    \begin{equation}
        \kappa_g(q) < \sqrt{z_0} \left( \frac{5-3z_0}{2(2-z_0)} \right) < \frac{17}{28} < 1,
    \end{equation}
    from which we deduce that $\partial \Om_{a,b}$ is not horoconvex. The proof is complete.
\end{proof}

\subsection{Proof of Theorem \ref{MAIN_COUNTER}}

We are now in a position to put together the previous Lemmas and conclude the proof of Theorem \ref{MAIN_COUNTER}. Notice that claims \ref{claim_one} and \ref{claim_two} are shown in Lemmas \ref{lemma_counter_domain} and \ref{lemma_counter_GC_notHC}.

Let us now prove claim \ref{claim_three_critical_points}. Set $z:= X^2 + Y^2 < 1$ and note that $\frac{(1-z)^2}{4} > 0$ in $\H^2$ and
    \begin{equation}
        \nabla^g u= \rho^{-2} \nabla^{g^{\R^2}} u = \frac{(1-z)^2}{4}  (\partial_X u\ \partial_X + \partial_Y u\ \partial_Y),
    \end{equation}
    hence $p \in \H^2$ is a critical point of $u$ if and only if, at $p=(X,Y)$,
    \begin{align}
        \partial_X u =  2X \left( a - \frac{1}{1-z} \right) = 0 \quad \text{and} \quad 
        \partial_Y u = -2Y \left( a + \frac{1}{1-z} \right) =0.
    \end{align}
    Since $a>1$ and $z<1,$ $a + \frac{1}{1-z}>0.$ Thus $\partial_X u = 0 \iff Y=0.$ For $Y=0,$ we then have $\partial_X u =0$ if and only if $2X \left( a - \frac{1}{1-X^2} \right)=0,$ i.e. when either $X=0$ or $X= \pm \sqrt{1 - \frac{1}{a}}.$ Since $0 < 1-\frac{1}{a}< 1,$ this gives three critical points of $u$ in $\H^2:$
    \begin{align}
        p_1 := (0,0), \quad
        p_2 := \left(\sqrt{1 - \frac{1}{a}}, 0 \right) \quad \text{and} \quad
        p_3 := \left(-\sqrt{1 - \frac{1}{a}}, 0 \right),
    \end{align}
    which all belong to $\Om_{a,b} = \{ u> 0\}$ because $u(p_1) = b > 0$ and $u(p_2)=u(p_3)=b+a-1-\log a > b,$ where the last inequality follows by $\log a = \int_1^a \frac{dt}{t} < a-1$ for $a>1.$ To see that $p_1$ is a saddle point, note that respectively along the $X$-axis and the $Y$-axis,%
    \begin{align}
        u(t,0) - b &= \log(1-t^2) + at^2 = (a-1)t^2 + O(t^4) > 0 \quad \forall \,t \neq 0 \text{ sufficiently small,} \\
        u(0,t) -b &=\log(1-t^2) - at^2 < 0 \qquad \qquad \qquad \qquad \quad \;\; \, \forall \, 0 < |t| < 1,
    \end{align}
    whence every neighbourhood of $p_1$ contains points where $u> b$ and $u< b.$ In order to see that $p_2$ and $p_3$ are strict local maxima, set $J(z):= \log(1-z) + az + b$ for $0 \leq z <1,$ and note that $u(X,Y) = J(z) - 2aY^2 \leq J(z),$ with equality holding when $Y=0.$ Also, $ J'(z) = a - \frac{1}{1-z}$ and $J''(z) = -\frac{1}{(1-z)^2}<0.$ Thus $J$ attains a unique maximum at $1 - \frac{1}{a},$ i.e. $u(X,Y) \leq J\left( 1 - \frac{1}{a} \right),$ with equality holding when $Y=0$ and $X^2 = 1-\frac{1}{a}.$ Consequently, every point $p\neq p_2$ belongs to the open neighbourhood $\Om_{a,b} \cap \{ X>0\},$ and similarly for $p_3.$ To show $p_1,$ $p_2$ and $p_3$ are nondegenerate critical points, recall that they all lie on $Y=0$, so that 
    \begin{align}
        \hess^g u (\partial_X, \partial_X)(X,0) &= - \frac{2(a-1-3aX^2)}{1-X^2}, \\
        \hess^g u (\partial_X, \partial_Y)(X,0) &= 0,\\
        \hess^g u (\partial_Y, \partial_Y)(X,0) &= \frac{2\left(1+a+(1-4a)X^2 + 3aX^4 \right)}{1-X^2},
    \end{align}
    hence
    \begin{align}
        \hess^g u(p_1) &= \begin{bmatrix}
            2(a-1) & 0 \\
            0 & -2(a+1)
        \end{bmatrix},\\
        \hess^g u(p_2) = \hess^g u\big(p_3) &= \begin{bmatrix}
            -4a(a-1) & 0 \\
            0 & -4a
        \end{bmatrix},
    \end{align}
    from which the nondegeneracy follows.
    
    We now prove claim \ref{claim_super_disconnected}. Let 
    \begin{equation}
        b < c_1 < a-1-\log a.,
    \end{equation}
    and consider the superlevel set $\Om_{a,b}^{c_1} := \{ u > c_1\}.$ Clearly $\Om_{a,b}^{c_1}$ is non-empty since $a-1-\log a > 0.$ Also, $p_2:= \left( \sqrt{1-\frac1a}, 0\right)$, $p_3:= \left( -\sqrt{1-\frac1a}, 0\right) \in \Om_{a,b}^{c_1} \subset \Om_{a,b}.$ Let $\gamma$ be the unique hyperbolic geodesic segment in $\Om_{a,b}$ joining the points $p_2$ and $p_3,$ which exists since $\Om_{a,b}$ is uniformly convex, and note that $\gamma$ is contained in the hyperbolic geodesic $(X,Y) \mapsto (X,0).$ Furthermore, one has that
    \begin{equation}
        u(0,Y) = \log(1-Y^2) -aY^2 + b \leq b < c_1,
    \end{equation}
    hence
    \begin{equation}
        \Om_{a,b}^{c_1} \cap \{ X=0\} = \emptyset.
    \end{equation}
    Therefore
    \begin{equation}
        \Om_{a,b}^{c_1} = \left( \Om_{a,b}^{c_1} \cap \{ X<0\} \right) \bigsqcup \left( \Om_{a,b}^{c_1} \cap \{ X>0\} \right),
    \end{equation}
    i.e. the superlevel set $\Om_{a,b}^{c_1}$ is the union of disjoint, non-empty, relatively open sets which contain $p_2$ and $p_3,$ respectively. Thus $\Om_{a,b}^{c_1}$ is disconnected, hence in particular not geodesically convex. Indeed, $\gamma$ contains the origin $p_1=(0,0) \notin \Om_{a,b}^c.$ 

    We now prove claim \ref{claim_super_connected}. For $p_1=(0,0),$ recall that $u(p_1) = b,$ $\nabla^g u \big|_{p_1} = 0,$ and
    \begin{equation}
        \hess^g u (p_1)  = 2 
        \begin{bmatrix}
                -1+a & 0  \\
                0 & -1-a 
        \end{bmatrix}
        \quad \Longrightarrow \quad \hess^g u  (\partial_X, \partial_X) (p_1)= 2(a-1) > 0.
    \end{equation}
    Let $q_t = (0,t),$ with $0 \leq t < 1.$ By continuity, there exists $\eta >0$ sufficiently small such that $u(q_t) >0$ and  $\hess^g u (\partial_X, \partial_X) (q_t) > 0$ for every $0 \leq t \leq \eta.$ Define
    \begin{equation}
        f(t) := u(0,t) = \log(1-t^2) - at^2 + b, \quad 0 \leq t < t^*,
    \end{equation}
    where $t^*$ is the unique solution of 
    \begin{equation}
        \log(1- (t^*)^2) - a (t^*)^2 + b =0.
    \end{equation}
    Note that $f(0) = b,$ while $f'(t) = -2t \left( \frac{1}{1-t^2} + a \right) < 0$ for $0<t<1,$ since $a>1.$ Hence $t \mapsto f(t)$ strictly decreases from $b$ at $p_1,$ to $0$ at $(0,t^*) \in \partial \Om_{a,b}.$ By setting $\varepsilon = b - f(\eta) \in (0, b)$, each $c_2 \in (b-\varepsilon, b)$ determines a unique $t_{c_2} \in (0, \eta)$ such that $u(q_{t_{c_2}}) = c_2.$ Write $q:= q_{t_{c_2}} = (0,{t_{c_2}})$ and $\Sigma_{c_2} := \{ u = c_2 \}$ for simplicity. Since $c_2 \in (b- \varepsilon, b),$ no point of $\Sigma_c$ is critical and so $du_p \neq 0$ for each $p \in \Sigma_c.$ By the Regular Level Set Theorem (see \cite[Corollary 5.14]{LEE_SM}), $\Sigma_c$ is a smooth embedded curve, and hence $T_q \Sigma_c = \ker \textnormal{d}_q u$ is one-dimensional. Moreover, since \begin{equation}
        \textnormal{d}_q u(\partial_X \big|_q) = \partial_X u (0,t_c) = 0,
    \end{equation}
    the non-zero vector $\partial_X \big|_q$ belongs to $\ker du_q$ and $T_q \Sigma_c = \operatorname{span}\{ \partial_X \big|_q\}.$
    Now, set $v:= \partial_X\big|_q$ and let $\gamma: (-\delta, \delta) \to \H^2$ be the affinely parameterised geodesic with $\gamma(0) = q,$ $\gamma'(0) = v$. Since $v \in T_q \Sigma_c,$ the geodesic equation $\nabla_{\gamma'}\gamma'=0$ gives
    \begin{align}
        (u \circ \gamma)'(0) &= \textnormal{d}_q u(v) = 0, \\
        (u \circ \gamma)''u(0) &= \hess^g u(v,v)(q) > 0,
    \end{align}
     hence $u \circ \gamma$ has a strict local minimum of value $c_2$ at $0.$ For sufficiently small $s \in (0, \delta),$ the points $\gamma(s)$ and $\gamma(-s)$ lie in $\Omega_{a,b}^{c_2} = \{ u >c_2 \}$ but the unique minimizing geodesic segment which joins them passes through the point $q \notin \Om_{a,b}^{c_2}.$ This proves $\Om_{a,b}^{c_2}$ is not geodesically convex. Finally, to see that $\Om_{a,b}^{c_2}$ is connected, we proceed as in the proof of Lemma \ref{lemma_counter_domain}, by noticing that for $p \in \Om_{a,b}^{c_2}$ and $0 \leq t \leq 1,$
     \begin{equation}
        u(tp) \geq (1-t^2) b + t^2 u(p) > c.
     \end{equation}
    Thus $\Om_{a,b}^{c_2}$ is geodesically starshaped about the origin $p_1= (0,0),$ hence path connected, and hence connected. This completes the proof.
 \cvd

\begin{figure}[ht!]
 \setlength{\captionindent}{0pt}
  \centering
  \includegraphics[width=0.6\textwidth]{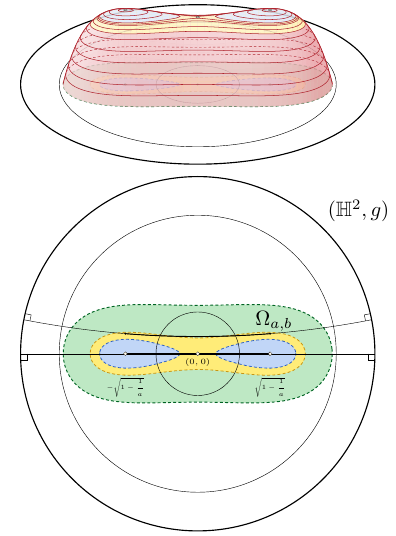}
  \caption{The bounded, smooth, geodesically convex, non-horoconvex domain $\Om_{a,b}=\{ u> 0\},$ with $a = 1.2$ and $b = 0.16748$. The boundary $\partial \Om_{a,b}$ is contained in the annulus $r_1 < \sqrt{X^2+Y^2}<r_2$, where $r_1 \approx 0.781736$ and $r_2 \approx 0.235702$. The two maxima and the saddle point of the \emph{torsion function} $u$ of $\Om_{a,b}$ are represented in white. The non geodesically convex, disconnected superlevel set $\Om_{a,b}^{c_1} = \{ u> c_1\},$ where $c_1 \approx 0.169245,$ is represented in blue, whilst the non geodesically convex, connected superlevel set $\Om_{a,b}^{c_2} = \{ u> c_2\} \supset \Om_{a,b}^{c_1},$ where $c_2 \approx 0.149798,$ is represented in yellow. The graph of $u$ in $\Om_{a,b}$ is represented above in red. }
  \label{fig_level_sets}
\end{figure}

\bigskip

\newpage

\noindent \textbf{AI Statement.} The authors acknowledge the use of artificial intelligence tools during the preparation and drafting of this manuscript. In particular, AI has been used to generate the figures, review the manuscript, identify typos, minor errors and inconsistencies, and to suggest simplifications to selected proofs. All final outputs were critically reviewed and approved by the authors, who maintain sole responsibility for the scientific content.

\medskip

\noindent \textbf{Acknowledgments.} A. Bisterzo acknowledges the support of the ``Centro di Ricerca Matematica Ennio De Giorgi'' and is a member of GNAMPA-INdAM. D. Raom acknowledges the support of the ``Dipartimento di Scienze di Base e Applicate per l'Ingegneria'' of the ``Universit\`a degli Studi di Roma \emph{La Sapienza}'' and of the research project \textit{``Geometry, Spectra, and Nonlinear Phenomena in Partial Differential Equations''} (Progetto di Ateneo 2025, Universit\`a degli Studi di Roma \emph{La Sapienza}). Both authors gratefully acknowledge the hospitality of the ``Centro di Ricerca Matematica Ennio De Giorgi'' within the framework of the \textit{Research in Pairs} program. The authors are also grateful to Luigi Provenzano for providing the idea for the counterexample in Theorem \ref{MAIN_COUNTER}.

\bibliographystyle{plain}
\bibliography{references_2}

\end{document}